\documentclass[12pt]{amsart}
\usepackage{amsfonts,amsthm,amssymb,amsmath}
\usepackage{mathrsfs}
\usepackage{xcolor}

\usepackage{graphicx}
\usepackage{bm}
\usepackage{float}
\usepackage{enumerate}
\usepackage[noadjust]{cite}
\usepackage[hidelinks]{hyperref}
\hypersetup{
  pdftitle={Multiple Solutions for Logarithmic Schrodinger Equations with Symmetry-Breaking Perturbations},
  pdfauthor={Chen Huang, Xian Zhang and Jiazheng Zhou},
  pdfsubject={Multiplicity for logarithmic Schrodinger equations under nonsymmetric gradient-dependent perturbations},
  pdfkeywords={logarithmic Schrodinger equation, perturbation from symmetry, gradient-dependent perturbation, quasilinear Schrodinger equation, multiple solutions}
}
\numberwithin{equation}{section}

\newtheorem{Theorem}{Theorem}
\newtheorem{Definition}{Definition}
\newtheorem{Lemma}{Lemma}
\theoremstyle{remark}
\newtheorem{Remark}{Remark}

\newcommand{\R}{\mathbb R}
\newcommand{\RN}{\mathbb R^N}
\newcommand{\dx}{\,\mathrm dx}
\newcommand{\into}{\int_{\mathbb R^N}}

\begin{document}
\title[Logarithmic Schr\"odinger Equations with Symmetry-Breaking Perturbations]{Multiple Solutions for Logarithmic Schr\"odinger Equations with Symmetry-Breaking Perturbations}

\author{Chen Huang}
\address{School of Mathematics, University of Shanghai for Science and Technology, Shanghai, 200093, P. R. China}
\email{chenhuangmath111@163.com}
\author{Xian Zhang}
\address{College of Economics and Management, Zhejiang University of Water Resources and Electric Power, Hangzhou, 310018, P. R. China}
\email{xianzhangmath@163.com}
\author[Jiazheng Zhou]{Jiazheng Zhou$^*$}
\address{Departamento de Matemática, Universidade de Brasília, Brasília, 70910900, Brazil}
\email{zhou@mat.unb.br}
\thanks{$^*$Corresponding author}


\begin{abstract}
We study the logarithmic Schr\"odinger equation
\begin{equation*}
 -\Delta u+V(x)u
 =u\log u^2-\epsilon\operatorname{div}\bigl(F_\xi(x,u,Du)\bigr)
 +\epsilon F_t(x,u,Du)\quad\text{in }\RN\ (N\ge3),
\end{equation*}
where the perturbation may depend on the gradient, may break the symmetry
$u\mapsto-u$, and is subject to no growth condition in $u$ or $Du$ at
infinity. We prove that for every $k\ge1$ there is $\epsilon_k>0$ such that,
for $|\epsilon|\le\epsilon_k$, the equation has at least $k$ nontrivial
radial solutions with distinct energies. In the proof we truncate the
perturbation and add $\frac\lambda p\into|u|^p\dx$, $1<p<2$, to the energy.
The modified functionals are of class $C^1$ on
$L^p(\RN)\cap H^1_r(\RN)$, so classical minimax theory applies. Since the
added term is unbounded on this space, the main point is to keep their energy levels uniformly
separated as the regularization parameter tends to zero. We do this by choosing the comparison maps at $\lambda=0$. A first-order equation for the radial flux gives a gradient bound independent of the truncation, and uniform exponential decay shows that the gaps persist as $\lambda\to0^+$. The result covers a logarithmic quasilinear Schr\"odinger equation with the term $\epsilon u\Delta(u^2)$, for either sign of $\epsilon$.
\end{abstract}
\maketitle

\section{Introduction and main result}

The logarithmic Schr\"odinger equation was proposed by Bia{\l}ynicki-Birula
and Mycielski \cite{Bialynicki1976} as a model of nonlinear wave mechanics.
Its standing waves lead to the elliptic problem
\[
 -\Delta u+V(x)u=u\log u^2\quad\text{in }\RN .
\]
When $V$ is constant, infinitely many radial solutions were obtained in
\cite{dAvenia2014}. We ask how much of
this multiplicity survives a small perturbation that breaks the symmetry
$u\mapsto-u$ and may depend on the gradient.

In this paper, we consider
\begin{equation}\label{eq1.1}
 -\Delta u+V(x)u
 =u\log u^2-\epsilon\operatorname{div}\bigl(F_\xi(x,u,Du)\bigr)
 +\epsilon F_t(x,u,Du)\quad\text{in }\RN,\ N\ge3.
\end{equation}
The potential $V$ is positive and radial, and $F(x,t,\xi)$ depends on $x$
and $\xi$ only through $|x|$ and $|\xi|$, so \eqref{eq1.1} is invariant
under rotations. Since $F$ need not be even in $t$, the symmetry
$u\mapsto-u$ is in general lost for $\epsilon\ne0$. The formal energy is
\begin{equation}\label{eq:energy}
 I_\epsilon(u)
 =\frac12\into\bigl(|Du|^2+(V(x)+1)u^2\bigr)\dx
 -\frac12\into u^2\log u^2\dx
 -\epsilon\into F(x,u,Du)\dx .
\end{equation}

Throughout we assume the following.

\medskip
\noindent{\bf(V)} $V\in C(\RN)\cap L^\infty(\RN)$, $V(x)=V(|x|)$, and
$V_0:=\inf_{\RN}V>0$.

\medskip
\noindent{\bf(F)} $F$ and $F_{\xi_i}$, $i=1,\ldots,N$, belong to
$C^1(\RN\times\R\times\RN,\R)$. Moreover, $F(x,0,\xi)=0$ and
$F(x,t,\xi)=\widehat F(|x|,t,|\xi|)$ for some function $\widehat
F:[0,\infty)\times\R\times[0,\infty)\to\R$. For every $R>0$ there is $C_R>0$
such that, for all $x\in\RN$, $|t|\le R$, $|\xi|\le R$ and $1\le i,j\le N$,
\[
 |F_t(x,t,\xi)|\le C_R|t|,
 \qquad
 |F_\xi(x,t,\xi)|\le C_R|\xi|,
\]
\[
 \Bigl|\frac{\partial^2F}{\partial t\partial\xi_j}\Bigr|
 +\Bigl|\frac{\partial^2F}{\partial\xi_i\partial\xi_j}\Bigr|
 \le C_R .
\]
Here $F_\xi=(F_{\xi_1},\ldots,F_{\xi_N})$.

\begin{Theorem}\label{thm1.1}
Assume ${\bf(V)}$ and ${\bf(F)}$. For every $k\in\mathbb N^+$ there is
$\epsilon_k>0$ such that, for every $|\epsilon|\le\epsilon_k$, equation
\eqref{eq1.1} has at least $k$ distinct nontrivial radial weak
solutions $u_1,\ldots,u_k$. Their energies are finite and satisfy
\[
 I_\epsilon(u_1)\ge1,\qquad
 I_\epsilon(u_{j+1})-I_\epsilon(u_j)\ge1\quad(1\le j\le k-1).
\]
\end{Theorem}

The main new points are the following.
\begin{enumerate}
\item[(a)] The perturbation may break the symmetry $u\mapsto-u$, may depend
on $Du$, and is subject to no growth condition at infinity. To the best of our
knowledge, no multiplicity result of this kind was known for the logarithmic
Schr\"odinger equation.
\item[(b)] We add the term $\lambda|u|_p^p/p$, $1<p<2$, to the energy and let
$\lambda\to0^+$. For every $\lambda>0$ this term is unbounded on
$L^p(\RN)\cap H^1_r(\RN)$, so the perturbed functionals are not uniformly
close to $I_\epsilon$. We still obtain $k$ solutions of the regularized problem
whose energies differ pairwise by more than $1$ for all small $\lambda$. These
gaps persist in the limit and give $k$ distinct solutions of \eqref{eq1.1}.
\item[(c)] The bound on $Du$ follows from a first-order equation for the
radial flux. In contrast to \cite[Lemma~4.10]{MR4946878}, the proof uses
neither $C^{1,\beta}$ regularity theory nor any derivative of $F_\xi$ with
respect to $x$.
\item[(d)] The modified functional combines a pointwise truncation in $(u,Du)$
with a cutoff in the $H^1$ norm. On $\RN$ the pointwise truncation alone does
not bound the perturbation. With the cutoff, the perturbation is bounded by a
constant multiple of $|\epsilon|$ on all of $L^p(\RN)\cap H^1_r(\RN)$, and no
decay of $F$ in $x$ is needed. The proof of the Palais--Smale condition then
splits into two simple cases: up to a subsequence, a Palais--Smale sequence
either lies where the modified functional coincides with the unperturbed one,
or is bounded in $H^1(\RN)$. Norm cutoffs are known for perturbations defined
on all of $H^1(\RN)$ \cite{JeanjeanLeCoz2006,AzzolliniAveniaPomponio2011}. The
present combination also allows arbitrary growth in $(u,Du)$, which makes it
effective for small perturbations on the whole space.
\end{enumerate}

\begin{Remark}
As an application, consider
\begin{equation}\label{eq:quasilinear-application}
 -\Delta u+V(x)u-\epsilon u\Delta(u^2)
 =u\log u^2+\epsilon\mu u^2
 \quad\text{in }\RN,
\end{equation}
where $\mu\ne0$ is fixed. The term $u\Delta(u^2)$ occurs in the modified
nonlinear Schr\"odinger equation
\cite{ColinJeanjean2004,LiuWangWang2003,PoppenbergSchmittWang2002}; see
\cite{HuangLuoZhou2026} for a logarithmic model. We take
\[
 F(x,t,\xi)=-t^2|\xi|^2+\frac\mu3t^3 ,
\]
so that $F_\xi=-2t^2\xi$ and $F_t=-2t|\xi|^2+\mu t^2$. For $|t|,|\xi|\le R$
we have
\[
 |F_\xi|\le2R^2|\xi|,\qquad |F_t|\le(2R^2+|\mu|R)|t| .
\]
The second derivatives in ${\bf(F)}$ are bounded on bounded sets, and
$F(x,0,\xi)=0$. By the identity
\[
 2\operatorname{div}(u^2Du)-2u|Du|^2=u\Delta(u^2),
\]
\eqref{eq:quasilinear-application} is \eqref{eq1.1} with this $F$, and
\eqref{eq:weak} provides its weak formulation. The term $\epsilon\mu u^2$
breaks the symmetry $u\mapsto -u$. Theorem~\ref{thm1.1} therefore gives at
least $k$ distinct nontrivial radial weak solutions of
\eqref{eq:quasilinear-application} for $0<|\epsilon|\le\epsilon_k$.
\end{Remark}
\begin{Remark}\label{rem:sign}
Both signs of $\epsilon$ are allowed in \eqref{eq:quasilinear-application}. For $\epsilon>0$ the quasilinear
term has the sign of the modified nonlinear Schr\"odinger equation. For
$\epsilon<0$ it does not: since $u\Delta(u^2)=2u^2\Delta u+2u|Du|^2$, the
principal part of \eqref{eq:quasilinear-application} in nondivergence form
is $-(1+2\epsilon u^2)\Delta u$, which degenerates where
$u^2=1/(2|\epsilon|)$. The solutions given by Theorem~\ref{thm1.1} stay
away from this set. They satisfy $|u|\le K$ with $K$ independent of
$\epsilon$ (see \eqref{eq:uniform-bounds} and Lemma~\ref{lem4.1}), and for
the $F$ of this equation the constant $C_K$ in \eqref{eq4.3} is at least $2K^2$, so the
choice \eqref{eq4.4} of $\epsilon_k$ gives
$2|\epsilon|u^2\le|\epsilon|C_K\le\frac18$. Along these solutions the
equation is uniformly elliptic.
\end{Remark}

Bahri and Berestycki \cite{BahriBerestycki1981}, Struwe \cite{Struwe1980} and
Rabinowitz \cite{Rabinowitz1982} showed that infinitely many solutions persist
under symmetry-breaking perturbations if the nonlinearity satisfies suitable
growth restrictions. For semilinear Dirichlet problems, Li and Liu
\cite{LiLiu2002} obtained any prescribed finite number of solutions for
sufficiently small $|\epsilon|$, without growth restrictions on the
perturbation. See also \cite{DegiovanniLancelotti1995} for perturbations of
even nonsmooth functionals. For quasilinear equations on bounded domains,
results of both types were obtained in
\cite{LiuZhao2013,ZhangTangChen2016,ZhangTang2017}. Jing, Liu and Liu \cite{MR4946878} used the theory of essential values to
treat three classes of elliptic equations in $\RN$, including one with
gradient-dependent perturbations. Related results for generalized quasilinear
equations in $\RN$ and for Schr\"odinger--Bopp--Podolsky systems were obtained
in \cite{HuangWangZhang2026,HuangDongZhang2026}. 

For $f(t):=t\log t^2$, we have $f(t)/t=\log t^2\to-\infty$ as $t\to0$, whereas \cite[Theorem~1.3]{MR4946878} requires $f(x,t)=o(t)$ at zero. The Ambrosetti--Rabinowitz condition assumed there also fails for this $f$. Moreover, the entropy integral $\into u^2\log u^2\dx$ can equal $-\infty$ for $u\in H^1(\RN)$. This difficulty has been treated by means of Orlicz-type spaces \cite{Cazenave1983}, nonsmooth critical point theory \cite{AlvesJi2020,dAvenia2014,JiSzulkin2016,SquassinaSzulkin2015} and
constrained minimization \cite{Shuai2019}. Other approaches include
approximation by power-type problems \cite{WangZhang2019} or by periodic
problems \cite{TanakaZhang2017} and penalization of the nonlinearity near the
origin \cite{GuerreroLopezNieto2010}. Following \cite{huang2026classlogarithmicschrodingerequations}, we regularize
the energy by adding $\lambda|u|_p^p/p$, $1<p<2$, and work in $X=L^p(\RN)\cap
H^1_r(\RN)$. This regularization was also used in \cite{HuangYangZhou2026} to
obtain sign-changing solutions. On $X$ the entropy integral is of class $C^1$.
Since $\into F(x,u,Du)\dx$ need not be finite on $X$, we truncate the
perturbation. We use the compact embedding $X\hookrightarrow L^2(\RN)$
(Lemma~\ref{lem:compact-embedding}) to verify the Palais--Smale condition
without the auxiliary parameter $\theta$ of~\cite{MR4946878}.

The main difficulty is to keep the $k$ solutions distinct as we let
$\lambda\to0^+$ with $\epsilon$ fixed. Given $k$ and a truncation radius $R$,
we need a range $|\epsilon|\le\epsilon(R,k)$ and a positive lower bound for
the energy gaps, both independent of $\lambda$. The truncated perturbation is
bounded by $C_R|\epsilon|$ on $X$. For every $\lambda>0$, however, the added
term $\lambda|u|_p^p/p$ is unbounded on $X$, so the uniform comparison on the
whole space used in \cite{MR4946878} does not apply directly. For $\epsilon=0$, let $q_{\lambda,n}$ be the minimax levels defined in
Section~2. Since the added term is nonnegative, $q_{\lambda,n}\ge q_{0,n}$. We
successively select $k$ indices $n$ with $q_{0,n}<q_{0,n+1}$. For each such
$n$ we choose a comparison map at $\lambda=0$ with maximum energy strictly
below $q_{0,n+1}$. The added term tends to zero uniformly on the compact
images of these maps. Thus $q_{\lambda,n+1}-q_{\lambda,n}$ stays bounded away
from zero for each selected $n$. To choose the next index, we extend the
comparison map to a half-ball as in Rabinowitz \cite{Rabinowitz1986} and bound
the energy on its image uniformly for $0\le\lambda\le1$. In this way we obtain
$k$ uniformly separated critical levels of the perturbed functional, with a
common upper bound independent of $\lambda$ and $R$ (Lemma~\ref{lem2.9}).

In Section~3 we use this upper bound to obtain $\|u\|_{H^1}+|u|_\infty\le C$
(Lemma~\ref{lem3.1}). To remove the truncation in $Du$, we still need
$|Du|_\infty\le C$ with $C$ independent of $\lambda$ and $R$. Jing, Liu and
Liu \cite[Lemma~4.10]{MR4946878} deduced this estimate from the $C^{1,\beta}$
regularity theory of Lieberman. In Lemma~\ref{lem11} we use the radial flux,
whose absolute value is comparable to $|Du|$. The weak formulation gives a
first-order equation for this flux. By integration we obtain the gradient
estimate without the uniform bound on $\partial_{x_i}F_{\xi_j}$ assumed
in~\cite{MR4946878}. We can now choose $R$ and remove the truncation. The estimates so far give only $\lambda|u|_p^p\le C$. The uniform exponential decay proved in Section~4 yields $|u|_p^p\le C$ and hence $\lambda|u|_p^p\to0$. Together with strong $H^1$ convergence, this decay gives convergence of the energies (Lemma~\ref{lem4.1}). Thus the energy gaps persist in the limit.
\section{Critical points of the perturbed functional}

We work in the space of radial functions
\[
 H^1_r(\RN):=\bigl\{u\in H^1(\RN):\ u(gx)=u(x)\ \text{for all }g\in O(N)
 \text{ and a.e.\ }x\in\RN\bigr\},
\]
equipped with the inner product and norm
\[
 \langle u,v\rangle:=\into\bigl(Du\cdot Dv+V(x)uv\bigr)\dx,
 \qquad
 \|u\|:=\langle u,u\rangle^{1/2}.
\]
By ${\bf(V)}$ this norm is equivalent to the usual one, and
$|u|_2^2\le V_0^{-1}\|u\|^2$. We write $|u|_s$ for the norm of $L^s(\RN)$,
$1\le s\le\infty$, put $2^*:=2N/(N-2)$, and set $t\log t^2=t^2\log t^2=0$
at $t=0$.

\begin{Definition}\label{def:solution}
A function $u\in H^1_r(\RN)$ is a \emph{weak solution} of \eqref{eq1.1} if
\[
\begin{gathered}
 u^2\log u^2\in L^1(\RN),\qquad u\log u^2\in L^2(\RN),\\
 F_\xi(x,u,Du)\in L^2(\RN;\RN),\qquad F_t(x,u,Du)\in L^2(\RN),
\end{gathered}
\]
and
\begin{equation}\label{eq:weak}
\begin{aligned}
 \into\bigl(Du\cdot D\phi+V(x)u\phi\bigr)\dx
 ={}&\into u\log u^2\,\phi\dx\\
 &+\epsilon\into\bigl(F_\xi(x,u,Du)\cdot D\phi+F_t(x,u,Du)\phi\bigr)\dx
\end{aligned}
\end{equation}
for every $\phi\in C_0^\infty(\RN)$. If, in addition,
$F(x,u,Du)\in L^1(\RN)$, we call $u$ a \emph{finite-energy critical point}
of $I_\epsilon$ and write $I_\epsilon'(u)=0$.
\end{Definition}

Each term in \eqref{eq:weak} is continuous with respect to $\phi$ in the
$H^1$ norm, so by density the identity holds for every $\phi\in H^1(\RN)$.

Even the unperturbed energy is not finite everywhere on $H^1_r(\RN)$. A smooth radial
function $u$ equal to $|x|^{-N/2}(\log|x|)^{-1}$ for $|x|\ge3$ belongs to
$H^1(\RN)$, but $\into u^2\log u^2\dx=-\infty$ and hence $I_0(u)=+\infty$.

Following \cite{huang2026classlogarithmicschrodingerequations}, we fix
$p\in(1,2)$ and let
\[
 X:=L^p(\RN)\cap H^1_r(\RN),\qquad \|u\|_X:=|u|_p+\|u\| .
\]
Fix $\sigma\in(0,\min\{2-p,2^*-2\})$. Then $\sigma<1$ and
$p<2-\sigma<2+\sigma<2^*$. There is $C_\sigma>0$ such that, for all
$t\in\R$,
\begin{equation}\label{eq:log-elementary}
 |t^2\log t^2|\le C_\sigma\bigl(|t|^{2-\sigma}+|t|^{2+\sigma}\bigr),
 \qquad
 |t\log t^2|\le C_\sigma\bigl(|t|^{1-\sigma}+|t|^{1+\sigma}\bigr).
\end{equation}
Since $t^2\log t^2\le0$ for $|t|\le1$, we also have
$(t^2\log t^2)_+\le2C_\sigma|t|^{2+\sigma}$.

\begin{Lemma}\label{lem:compact-embedding}
The embedding $X\hookrightarrow L^s(\RN)$ is continuous for
$s\in[p,2^*]$ and compact for $s\in(p,2^*)$. Moreover,
\[
 \mathcal L(u):=\frac12\into u^2\log u^2\dx
\]
belongs to $C^1(X,\R)$, and
\[
 \langle\mathcal L'(u),\phi\rangle=\into\bigl(u\log u^2+u\bigr)\phi\dx,
 \qquad u,\phi\in X.
\]
\end{Lemma}

\begin{proof}
The embedding is continuous by Sobolev's inequality and interpolation
between $L^p(\RN)$ and $L^{2^*}(\RN)$. By Strauss' lemma \cite{Strauss1977},
$H^1_r(\RN)\hookrightarrow L^s(\RN)$ is compact for $s\in(2,2^*)$. Let
$s\in(p,2]$ and fix $s_1\in(2,2^*)$. Write
$\frac1s=\frac{1-\nu}p+\frac{\nu}{s_1}$ with $\nu\in(0,1)$. If
$u_n\rightharpoonup0$ in $X$, then $|u_n|_p\le C$ and $|u_n|_{s_1}\to0$.
Interpolation gives
\[
 |u_n|_s\le|u_n|_p^{1-\nu}|u_n|_{s_1}^{\nu}\to0 .
\]
This proves compactness throughout the stated range.

For the entropy term, let $g(t)=t\log t^2+t$. Choose a smooth cutoff
$\chi$ equal to one on $[-1,1]$ and zero outside $[-2,2]$.
By \eqref{eq:log-elementary}, $|\chi(t)g(t)|\le C|t|^{1-\sigma}$ and
$|(1-\chi(t))g(t)|\le C|t|^{1+\sigma}$. The corresponding superposition
(Nemytskii) operators are continuous from $L^{2-\sigma}(\RN)$ and $L^{2+\sigma}(\RN)$ into
their respective dual spaces. By H\"older's inequality and the continuous
embeddings of $X$ into $L^{2-\sigma}(\RN)$ and $L^{2+\sigma}(\RN)$, the map
\[
 X\longrightarrow X^*,\qquad
 u\longmapsto\Bigl(\phi\longmapsto\into g(u)\phi\dx\Bigr)
\]
is continuous.
Integrating along the segment from $u$ to $u+\phi$ now gives the stated
Fr\'echet derivative.
\end{proof}

For $\lambda\in[0,1]$ and $u\in X$ let
\begin{equation}\label{eq:I0}
 I_{0,\lambda}(u):=\frac12\into\bigl(|Du|^2+(V(x)+1)u^2\bigr)\dx
 +\frac\lambda p\into|u|^p\dx-\frac12\into u^2\log u^2\dx .
\end{equation}
By Lemma~\ref{lem:compact-embedding}, $I_{0,\lambda}\in C^1(X,\R)$ and
\begin{equation}\label{eq:I0prime}
 \langle I_{0,\lambda}'(u),\phi\rangle
 =\into\bigl(Du\cdot D\phi+V(x)u\phi\bigr)\dx
 +\lambda\into|u|^{p-2}u\phi\dx-\into u\log u^2\,\phi\dx .
\end{equation}
The formal energy including the perturbation is
\begin{equation}\label{eq:reg-energy}
 I_{\epsilon,\lambda}(u):=I_{0,\lambda}(u)-\epsilon\into F(x,u,Du)\dx .
\end{equation}

To define the perturbation on all of $X$, fix once and for all a function
$\eta\in C^\infty(\R,[0,1])$ with $\eta=1$ on $(-\infty,0]$, $\eta=0$ on
$[1,\infty)$ and $|\eta'|\le2$. For $R>1$ put $\eta_R(t):=\eta(|t|-R)$. This
function is even, belongs to $C_0^\infty(\R)$ and satisfies
\[
 0\le\eta_R\le1,\qquad
 \eta_R(t)=1\ \ (|t|\le R),\qquad
 \eta_R(t)=0\ \ (|t|\ge R+1),\qquad
 |\eta_R'|\le2 .
\]
Moreover,
$|t\eta_R'(t)|\le2(R+1)$. For $t\in\R$ and $\xi\in\RN$ write
$\bar t:=\eta_R(t)t$ and $\bar\xi:=\eta_R(|\xi|^2)\xi$. Let
\[
 F_R(x,t,\xi):=F(x,\bar t,\bar\xi),\qquad
 P_R(u):=\into F_R(x,u,Du)\dx,
\]
and define the truncated functional
\begin{equation}\label{eq:trunc}
 I_{\epsilon,\lambda,R}(u):=I_{0,\lambda}(u)-\epsilon\,\eta_R(\|u\|^2)P_R(u),
 \qquad u\in X .
\end{equation}
Here and below, $C_R$ denotes a positive constant depending only on
$R$, $N$, $\sigma$, $V$ and $F$; its value may change from line to line.

\begin{Lemma}\label{lem2.1}
For all $x,t,\xi$ and all $u\in X$,
\begin{equation}\label{eq2.1}
 |F_R(x,t,\xi)|\le C_Rt^2,\qquad
 |P_R(u)|\le C_R|u|_2^2\le C_R\|u\|^2,\qquad
 \eta_R(\|u\|^2)|P_R(u)|\le C_R .
\end{equation}
In particular,
\begin{equation}\label{eq2.13}
 \bigl|I_{\epsilon,\lambda,R}(u)-I_{0,\lambda}(u)\bigr|\le C_R|\epsilon|,
 \qquad u\in X,\ \lambda\in[0,1].
\end{equation}
\end{Lemma}

\begin{proof}
We have $|\bar t|\le\min\{|t|,R+1\}$ and
$|\bar\xi|\le\sqrt{R+1}\le R+1$. Since $F(x,0,\bar\xi)=0$, ${\bf(F)}$ with
$R+1$ in place of $R$ gives
\[
 |F_R(x,t,\xi)|=\Bigl|\int_0^{\bar t}F_t(x,s,\bar\xi)\,\mathrm ds\Bigr|
 \le C_{R+1}\int_0^{|\bar t|}s\,\mathrm ds\le C_Rt^2 .
\]
The second bound follows by integration. On the support of
$\eta_R(\|u\|^2)$ we have $\|u\|^2\le R+1$, which gives the third bound
and hence \eqref{eq2.13}.
\end{proof}

The next lemma is the analogue of \cite[Lemma~4.4]{MR4946878} under
${\bf(F)}$.

\begin{Lemma}\label{lem2.2}
Let
\[
 \alpha(x,t,\xi):=\eta_R(|\xi|^2)F_\xi(x,\bar t,\bar\xi)
 +2\eta_R'(|\xi|^2)\bigl[F_\xi(x,\bar t,\bar\xi)\cdot\xi\bigr]\xi,
\]
\[
 \beta(x,t,\xi):=F_t(x,\bar t,\bar\xi)
 \bigl(\eta_R'(t)t+\eta_R(t)\bigr).
\]
Then $\alpha=\partial_\xi F_R$, $\beta=\partial_t F_R$, and for all
$x,t,\xi$ and $1\le i,j\le N$:
\begin{enumerate}
\item[${\bf(a)}$] $|\alpha(x,t,\xi)|\le C_R|\xi|$;
\item[${\bf(b)}$] $|\beta(x,t,\xi)|\le C_R|t|$;
\item[${\bf(c)}$] $\bigl|\partial_t\alpha_i\bigr|+\bigl|\partial_{\xi_j}\alpha_i\bigr|\le C_R$.
\end{enumerate}
\end{Lemma}

\begin{proof}
The maps $S(t)=\eta_R(t)t$ and $T(\xi)=\eta_R(|\xi|^2)\xi$ are smooth
with compact support, so $S'$, $DT$ and $D^2T$ are bounded. With all
derivatives of $F$ evaluated at $(x,S(t),T(\xi))$, the chain rule gives
\[
 \alpha=DT(\xi)^\top F_\xi,\qquad \beta=S'(t)F_t .
\]
Since $|S(t)|\le |t|$ and $|T(\xi)|\le|\xi|$, the first derivative
bounds in ${\bf(F)}$ give (a) and (b). Differentiating $\alpha$ with
respect to $t$ gives $\partial_t\alpha=S'DT^\top\partial_tF_\xi$.
For $h\in\RN$,
\[
 D_\xi\alpha[h]=(D^2T[h,\cdot])^\top F_\xi
                 +DT^\top F_{\xi\xi}DT h .
\]
Since $S$ and $T$ take values in $[-R-1,R+1]$ and in the ball of radius
$\sqrt{R+1}$, assumption ${\bf(F)}$ bounds $F_\xi$ and the derivatives of
$F_\xi$ appearing here, uniformly in $x$, and (c) follows.
\end{proof}

By Lemmas~\ref{lem2.1} and~\ref{lem2.2}, $P_R$ is $C^1$ on $H^1_r(\RN)$.
Indeed, if $u_n\to u$ in $H^1(\RN)$, every subsequence has a further
subsequence along which $(u_n,Du_n)\to(u,Du)$ almost everywhere with an
$L^2$ majorant; by (a), (b) and dominated convergence the corresponding
$\alpha$ and $\beta$ converge in $L^2$, and this gives continuity of the
derivative obtained by integrating along line segments. Together with
Lemma~\ref{lem:compact-embedding} and the product rule, this shows that
$I_{\epsilon,\lambda,R}\in C^1(X,\R)$ and that, for every $\phi\in X$,
\begin{equation}\label{eq2.3}
\begin{aligned}
 \langle I_{\epsilon,\lambda,R}'(u),\phi\rangle
 ={}&\langle I_{0,\lambda}'(u),\phi\rangle
 -2\epsilon\eta_R'(\|u\|^2)\langle u,\phi\rangle P_R(u)\\
 &-\epsilon\eta_R(\|u\|^2)\into
 \bigl(\alpha(x,u,Du)\cdot D\phi+\beta(x,u,Du)\phi\bigr)\dx .
\end{aligned}
\end{equation}

Recall that $J\in C^1(X,\R)$ satisfies the Palais--Smale condition if every
sequence $\{u_n\}\subset X$ with bounded energies $J(u_n)$ and
$J'(u_n)\to0$ in $X^*$ has a convergent subsequence.

\begin{Lemma}\label{lem:boundedPS}
For every $R>1$ there is $\epsilon(R)>0$, independent of $\lambda$, with the
following property. Let $\lambda\in(0,1]$ and $|\epsilon|\le\epsilon(R)$. If
$\{u_n\}$ is bounded in $X$ and $I_{\epsilon,\lambda,R}'(u_n)\to0$ in $X^*$,
then $\{u_n\}$ has a subsequence that converges in $X$.
\end{Lemma}

\begin{proof}
By reflexivity and Lemma~\ref{lem:compact-embedding}, after passage
to a subsequence,
\[
 u_n\rightharpoonup u_0\ \text{in }X,\qquad
 u_n\to u_0\ \text{in }L^s(\RN)\ (p<s<2^*),\qquad
 u_n\to u_0\ \text{a.e.}
\]
Set $w_n:=u_n-u_0$. Since $w_n\rightharpoonup0$ in $X$ and
$I_{\epsilon,\lambda,R}'(u_n)\to0$ in $X^*$, we have
\[
\begin{aligned}
 \bigl|\langle I_{\epsilon,\lambda,R}'(u_n),w_n\rangle\bigr|
 &\le\|I_{\epsilon,\lambda,R}'(u_n)\|_{X^*}\|w_n\|_X=o(1),\\
 \langle u_n,w_n\rangle
 &=\|w_n\|^2+\langle u_0,w_n\rangle=\|w_n\|^2+o(1).
\end{aligned}
\]
Moreover, $p<2-\sigma<2+\sigma<2^*$, so
$w_n\to0$ in $L^{2-\sigma}(\RN)\cap L^{2+\sigma}(\RN)$. Thus
\eqref{eq:log-elementary} and H\"older's inequality give
\begin{equation}\label{eq2.17-new}
 \Bigl|\into u_n\log u_n^2\,w_n\dx\Bigr|
 \le C_\sigma\bigl(|u_n|_{2-\sigma}^{1-\sigma}|w_n|_{2-\sigma}
 +|u_n|_{2+\sigma}^{1+\sigma}|w_n|_{2+\sigma}\bigr)=o(1).
\end{equation}
By \eqref{eq2.1}, $|\eta_R'|\le2$ and
$\eta_R'(\|u_n\|^2)=0$ for $\|u_n\|^2\ge R+1$,
\begin{equation}\label{eq2.18-new}
 \bigl|\eta_R'(\|u_n\|^2)\langle u_n,w_n\rangle P_R(u_n)\bigr|
 \le C_R\|w_n\|^2+o(1).
\end{equation}
By Lemma~\ref{lem2.2}(c),
\[
 |\alpha(x,u_n,Du_n)-\alpha(x,u_n,Du_0)|\le C_R|Dw_n|,
 \qquad
 |\alpha(x,u_n,Du_0)-\alpha(x,u_0,Du_0)|\le C_R|u_n-u_0| .
\]
The second estimate gives $\alpha(x,u_n,Du_0)\to\alpha(x,u_0,Du_0)$ in
$L^2(\RN)$. Pairing this convergence with $Dw_n\rightharpoonup0$ in $L^2(\RN)$ yields
\begin{equation}\label{eq2.19-new}
\begin{aligned}
 \Bigl|\into\alpha(x,u_n,Du_n)\cdot Dw_n\dx\Bigr|
 &\le C_R\|w_n\|^2+\Bigl|\into\alpha(x,u_n,Du_0)\cdot Dw_n\dx\Bigr|\\
 &\le C_R\|w_n\|^2+o(1).
\end{aligned}
\end{equation}
By Lemma~\ref{lem2.2}(b),
\begin{equation}\label{eq2.20-new}
 \Bigl|\into\beta(x,u_n,Du_n)w_n\dx\Bigr|\le C_R|u_n|_2|w_n|_2=o(1).
\end{equation}
Inserting \eqref{eq2.17-new}--\eqref{eq2.20-new} into \eqref{eq2.3} yields
\begin{equation}\label{eq2.21-new}
 (1-C_R'|\epsilon|)\|w_n\|^2+\lambda\into|u_n|^{p-2}u_nw_n\dx\le o(1).
\end{equation}
Here $C_R'>0$ depends only on $R$, $N$, $\sigma$, $V$ and $F$, and it
stays fixed from now on. Let $\epsilon(R):=1/(2C_R')$. Since $t\mapsto|t|^{p-2}t$ is nondecreasing and
$w_n\rightharpoonup0$ in $L^p(\RN)$,
\[
 \into|u_n|^{p-2}u_nw_n\dx\ge\into|u_0|^{p-2}u_0w_n\dx=o(1).
\]
For $|\epsilon|\le\epsilon(R)$, \eqref{eq2.21-new} therefore gives
$u_n\to u_0$ in $H^1_r(\RN)$.

Subtracting $\lambda\into|u_0|^{p-2}u_0w_n\dx$ from both sides of
\eqref{eq2.21-new} gives
\[
\begin{aligned}
 0&\le\lambda\into\bigl(|u_n|^{p-2}u_n-|u_0|^{p-2}u_0\bigr)w_n\dx\\
 &\le o(1)-(1-C_R'|\epsilon|)\|w_n\|^2-\lambda\into|u_0|^{p-2}u_0w_n\dx=o(1).
\end{aligned}
\]
The first inequality follows from monotonicity. For the last equality, we used
$\|w_n\|\to0$ and $w_n\rightharpoonup0$ in $L^p(\RN)$, with
$|u_0|^{p-2}u_0\in L^{p/(p-1)}(\RN)$. Since $\lambda>0$ is fixed,
\[
 \into\bigl(|u_n|^{p-2}u_n-|u_0|^{p-2}u_0\bigr)(u_n-u_0)\dx\to0 .
\]
By H\"older's inequality, the left-hand side is at least
$\bigl(|u_n|_p^{p-1}-|u_0|_p^{p-1}\bigr)\bigl(|u_n|_p-|u_0|_p\bigr)\ge0$.
Hence $|u_n|_p\to|u_0|_p$, and by uniform convexity of $L^p(\RN)$ we get
$u_n\to u_0$ in $L^p(\RN)$ as well, that is, in $X$.
\end{proof}

\begin{Lemma}\label{lem2.3}
For every fixed $\lambda\in(0,1]$, $I_{0,\lambda}$ satisfies the
Palais--Smale condition.
\end{Lemma}

\begin{proof}
For coercive potentials this is proved in
\cite{huang2026classlogarithmicschrodingerequations,HuangYangZhou2026},
where compactness comes from the growth of $V$; here it comes from radial
symmetry (Lemma~\ref{lem:compact-embedding}). We use the logarithmic Sobolev
inequality \cite[Theorem~8.14]{MR1817225}: for $0\ne u\in H^1(\RN)$ and $\kappa>0$,
\[
 \into u^2\log u^2\dx
 \le\frac{\kappa^2}\pi|Du|_2^2+\bigl(\log|u|_2^2-N(1+\log\kappa)\bigr)|u|_2^2 .
\]
Take $\kappa^2=\pi/2$. Then $1+\log\kappa>0$, and
\begin{equation}\label{eq:log-sobolev}
 \into u^2\log u^2\dx\le\frac12|Du|_2^2+|u|_2^2\log\bigl(1+|u|_2^2\bigr),
 \qquad u\in H^1(\RN).
\end{equation}

Let $\{u_n\}$ be a Palais--Smale sequence for $I_{0,\lambda}$. Combining
\eqref{eq:I0} and \eqref{eq:I0prime} gives, with $C$ independent of $n$,
\[
 |u_n|_2^2+\frac{2-p}p\lambda|u_n|_p^p
 =2I_{0,\lambda}(u_n)-\langle I_{0,\lambda}'(u_n),u_n\rangle
 \le C(1+\|u_n\|_X).
\]
Since $I_{0,\lambda}(u_n)\le C$, \eqref{eq:log-sobolev} gives
\[
 \frac14\|u_n\|^2\le C+\frac12|u_n|_2^2\log\bigl(1+|u_n|_2^2\bigr)
 \le C(1+\|u_n\|_X)^{3/2},
\]
where we used $\log(1+\tau)\le(1+\tau)^{1/2}$ for $\tau\ge0$. Hence
\[
 \|u_n\|_X=|u_n|_p+\|u_n\|
 \le C\lambda^{-1/p}(1+\|u_n\|_X)^{1/p}+C(1+\|u_n\|_X)^{3/4}.
\]
Both exponents on the right are less than one, so $\{u_n\}$ is bounded
in $X$. Lemma~\ref{lem:boundedPS} with $\epsilon=0$ and any $R>1$ gives a convergent
subsequence.
\end{proof}

\begin{Lemma}\label{lem2.4}
For every finite-dimensional subspace $E\subset X$ there is $\rho_E>0$,
independent of $\lambda\in[0,1]$, such that $I_{0,\lambda}(u)\le0$ for
$u\in E$ with $\|u\|\ge\rho_E$.
\end{Lemma}

\begin{proof}
Let $u=te$ with $t\ge1$, $e\in E$ and $\|e\|=1$. On $E$ all norms are
equivalent, so the unit sphere of $E$ is compact in $X$. By the proof of
Lemma~\ref{lem:compact-embedding} and \eqref{eq:log-elementary}, there are $C_{E,1},C_{E,2},C_{E,3}>0$,
depending only on $E$, such that
\[
 |e|_p^p\le C_{E,1},\qquad |e|_2^2\ge C_{E,2},\qquad
 \Bigl|\into e^2\log e^2\dx\Bigr|\le C_{E,3}.
\]
Since $|e|_2^2\le V_0^{-1}$ and $\lambda\le1$,
\[
\begin{aligned}
 I_{0,\lambda}(te)
 &=\frac{t^2}2\bigl(\|e\|^2+|e|_2^2\bigr)+\frac{\lambda t^p}p|e|_p^p
 -\frac{t^2}2\log t^2\,|e|_2^2-\frac{t^2}2\into e^2\log e^2\dx\\
 &\le\frac{1+V_0^{-1}}2t^2+\frac{C_{E,1}}pt^p
 -\frac{C_{E,2}}2t^2\log t^2+\frac{C_{E,3}}2t^2 .
\end{aligned}
\]
Since $p<2$, the right-hand side tends to $-\infty$ as $t\to\infty$,
uniformly in $e$ and in $\lambda\in[0,1]$.
\end{proof}

\begin{Lemma}\label{lem2.6}
Let $R>1$ and let $\epsilon(R)$ be the number in Lemma~\ref{lem:boundedPS}.
Then $I_{\epsilon,\lambda,R}$ satisfies the Palais--Smale condition for
every $\lambda\in(0,1]$ and $|\epsilon|\le\epsilon(R)$.
\end{Lemma}

\begin{proof}
Fix $\lambda\in(0,1]$ and $|\epsilon|\le\epsilon(R)$. Let $\{u_n\}\subset X$ satisfy
\begin{equation}\label{eq2.14}
 I_{\epsilon,\lambda,R}(u_n)\to c,\qquad
 I_{\epsilon,\lambda,R}'(u_n)\to0\ \text{in }X^* .
\end{equation}
Up to a subsequence, one of the following two cases holds.

\medskip
\noindent\textbf{Case 1.} $\|u_n\|^2\ge R+1$ for all $n$. Then $\eta_R$
and $\eta_R'$ vanish at $\|u_n\|^2$, so $I_{\epsilon,\lambda,R}$ and
$I_{0,\lambda}$ have the same values and derivatives at each $u_n$, and
Lemma~\ref{lem2.3} applies.

\medskip
\noindent\textbf{Case 2.} $\|u_n\|^2<R+1$ for all $n$. By
\eqref{eq:log-elementary}, Sobolev's inequality and \eqref{eq2.13},
\[
 c+o(1)=I_{\epsilon,\lambda,R}(u_n)
 \ge\frac\lambda p|u_n|_p^p-\frac12\into(u_n^2\log u_n^2)_+\dx-C_R|\epsilon|
 \ge\frac\lambda p|u_n|_p^p-C_R .
\]
Since $\lambda>0$ is fixed, the sequence is bounded in $L^p$ and hence in
$X$. Lemma~\ref{lem:boundedPS} gives a convergent subsequence.
\end{proof}

We shall use the following deformation lemma to obtain critical values of the regularized functional.
\begin{Lemma}[\cite{MR1400007,Rabinowitz1986}]\label{lem2.7}
Let $J\in C^1(X,\R)$ satisfy the Palais--Smale condition and suppose that
$c$ is not a critical value of $J$. For every $\bar\theta>0$ there are
$\theta\in(0,\bar\theta)$ and $\varrho\in C([0,1]\times X,X)$ such that
\begin{enumerate}
\item[(i)] $\varrho(0,u)=u$ and $J(\varrho(t,u))\le J(u)$ for $t\in[0,1]$;
\item[(ii)] $\varrho(t,u)=u$ if $J(u)\le c-\bar\theta$ or
$J(u)\ge c+\bar\theta$;
\item[(iii)] $J(\varrho(1,u))\le c-\theta$ if $J(u)\le c+\theta$.
\end{enumerate}
\end{Lemma}

Let $C_{0,r}^\infty(\RN)$ be the set of radial functions in
$C_0^\infty(\RN)$. Choose linearly independent functions
$\psi_1,\psi_2,\ldots\in C_{0,r}^\infty(\RN)$ whose span is dense in $X$
and in $H^1_r(\RN)$. The Gram--Schmidt process for
$\langle\cdot,\cdot\rangle$ gives an orthonormal sequence
$\{\varphi_j\}\subset C_{0,r}^\infty(\RN)$ with
$\operatorname{span}\{\varphi_1,\ldots,\varphi_j\}
=\operatorname{span}\{\psi_1,\ldots,\psi_j\}$ for all $j$. Let
$D_0:=\{0\}$, $X_0:=X$, and for $j\ge1$
\[
 D_j:=\operatorname{span}\{\varphi_1,\ldots,\varphi_j\},
 \qquad
 X_j:=\{u\in X:\ \langle u,v\rangle=0\ \text{for all }v\in D_j\}.
\]

\begin{Lemma}\label{lem:orthogonal-decomposition}
For $j\ge1$, $X_j$ is closed in $X$, $X_{j+1}\subset X_j$,
$\varphi_{j+1}\in X_j$, $X=D_j\oplus X_j$, and
\[
 \|v+w\|^2=\|v\|^2+\|w\|^2,\qquad v\in D_j,\ w\in X_j .
\]
\end{Lemma}

\begin{proof}
Each coordinate functional $u\mapsto\langle u,\varphi_i\rangle$ is continuous
on $X$ by the continuous embedding into $H^1_r(\RN)$. The intersection of their
first $j$ kernels is $X_j$, which gives closedness and $X_{j+1}\subset X_j$.
Orthonormality gives $\varphi_{j+1}\in X_j$. For $u\in X$,
\[
 u-\sum_{i=1}^j\langle u,\varphi_i\rangle\varphi_i\in X_j .
\]
This yields the decomposition, which is direct because $D_j\cap X_j$
consists of vectors orthogonal to themselves. The norm identity follows
from $\langle v,w\rangle=0$.
\end{proof}

Let
\[
 \vartheta_j:=\sup\bigl\{|u|_{2+\sigma}:\ u\in X_{j-1},\ \|u\|=1\bigr\}.
\]
The numbers $\vartheta_j$ decrease to zero. Indeed, they are nonincreasing
by inclusion of the spaces $X_j$. If they were bounded below by $c>0$,
we could find $u_j\in X_{j-1}$ with $\|u_j\|=1$ and
$|u_j|_{2+\sigma}\ge c/2$. Passing to a subsequence, we would have
$u_j\rightharpoonup u$ in $H^1_r(\RN)$. For each $m$, orthogonality to
$\varphi_m$ holds for all $j\ge m+1$ and passes to the limit. Density
then gives $u=0$, while the compact embedding into $L^{2+\sigma}(\RN)$ gives
$|u_j|_{2+\sigma}\to0$, a contradiction.

Since $X_{j-1}\ne\{0\}$, we have $\vartheta_j>0$, and
\[
 r_j:=\bigl(4C_\sigma\vartheta_j^{2+\sigma}\bigr)^{-1/\sigma}\to\infty .
\]
If $u\in X_{j-1}$, $\|u\|=r_j$ and $\lambda\in[0,1]$, then
$|u|_{2+\sigma}\le\vartheta_jr_j$, and \eqref{eq:log-elementary} gives
\begin{equation}\label{eq:uniform-lower-level}
 I_{0,\lambda}(u)\ge I_{0,0}(u)
 \ge\frac12\|u\|^2-C_\sigma|u|_{2+\sigma}^{2+\sigma}
 \ge\frac12r_j^2-C_\sigma\vartheta_j^{2+\sigma}r_j^{2+\sigma}
 =\frac14r_j^2 .
\end{equation}

Applying Lemma~\ref{lem2.4} in each $D_n$, we choose a strictly increasing
sequence $\{\rho_n\}$ such that
\begin{equation}\label{eq:rho-final-choice}
 \rho_n>r_n
 \quad\text{and}\quad
 I_{0,\lambda}(u)\le0\ \ \text{for }u\in D_n,\ \|u\|\ge\rho_n,\
 \lambda\in[0,1].
\end{equation}
For $\rho>0$ let $\mathcal B_\rho:=\{u\in X:\|u\|\le\rho\}$ and
$\partial \mathcal B_\rho:=\{u\in X:\|u\|=\rho\}$. Let $Q_n:=\mathcal B_{\rho_n}\cap D_n$,
\[
 \mathcal G_n:=\bigl\{H\in C(Q_n,X):\ H\text{ is odd and }
 H=\mathrm{id}\text{ on }\partial \mathcal B_{\rho_n}\cap D_n\bigr\},
\]
and
\[
 q_{\lambda,n}:=\inf_{H\in\mathcal G_n}\sup_{v\in Q_n}I_{0,\lambda}(H(v)),
 \qquad\lambda\in[0,1].
\]

\begin{Lemma}\label{lem:genus-intersection}
If $H\in\mathcal G_n$ and $0<r<\rho_n$, then $H(Q_n)\cap X_{n-1}\cap\partial \mathcal B_r\ne\varnothing$.
\end{Lemma}

\begin{proof}
Let $\Omega:=\{v\in D_n:\ \|v\|<\rho_n,\ \|H(v)\|<r\}$. Since $H$ is odd
and continuous, $\Omega$ is a bounded symmetric open neighborhood of $0$ in
$D_n$. Because $H$ is the identity on $\partial \mathcal B_{\rho_n}\cap D_n$ and
$r<\rho_n$, the closure of $\Omega$ lies in the interior of $Q_n$, and
therefore $\|H(v)\|=r$ for $v\in\partial\Omega$. By the Borsuk--Ulam
theorem in genus form \cite{Rabinowitz1986}, $\gamma(\partial\Omega)=n$. Here $\gamma(K)$ is the
least $m$ such that there is a continuous odd map
$K\to\R^m\setminus\{0\}$. Let $n\ge2$ and suppose the intersection is
empty. Then
\[
 v\longmapsto\bigl(\langle H(v),\varphi_1\rangle,\ldots,
 \langle H(v),\varphi_{n-1}\rangle\bigr)
\]
is a continuous odd map from $\partial\Omega$ into
$\R^{n-1}\setminus\{0\}$, contrary to $\gamma(\partial\Omega)=n$. For
$n=1$ we have $X_0=X$ and $\partial\Omega\ne\varnothing$, and $H(v)$ lies in the
intersection for every $v\in\partial\Omega$.
\end{proof}

Lemma~\ref{lem:genus-intersection} with $r=r_n$ and
\eqref{eq:uniform-lower-level} give
\begin{equation}\label{eq:q-divergence}
 \frac14r_n^2\le q_{0,n}\le q_{\lambda,n}<\infty,
 \qquad\lambda\in[0,1],
\end{equation}
where the middle inequality holds because $I_{0,\lambda}$ is nondecreasing
in $\lambda$, and $q_{\lambda,n}$ is finite because the identity belongs to
$\mathcal G_n$ and $Q_n$ is compact. The numbers $q_{0,n}$ serve as
comparison levels.

Following Rabinowitz \cite[pp.~66--67]{Rabinowitz1986}, for
$n\in\mathbb N^+$ let
\[
 U_n:=\bigl\{u\in D_{n+1}:\ \|u\|\le\rho_{n+1},\
 \langle u,\varphi_{n+1}\rangle\ge0\bigr\},
\]
\[
 \mathcal A_n:=\bigl\{u\in U_n:\ \|u\|=\rho_{n+1}\bigr\}
 \cup\bigl\{u\in D_n:\ \rho_n\le\|u\|\le\rho_{n+1}\bigr\},
\]
\[
 \mathcal K_n:=\bigl\{H\in C(U_n,X):\ H|_{Q_n}\in\mathcal G_n\ \text{and}\
 H=\mathrm{id}\ \text{on }\mathcal A_n\bigr\}.
\]
Thus $Q_n$ is the central part of the flat face of $U_n$, and $Q_n$ and
$\mathcal A_n$ together form the boundary of $U_n$ relative to $D_{n+1}$.

\begin{Lemma}\label{lem2.9}
Let $k\in\mathbb N^+$ and $R>1$. There are $\bar\lambda_k\in(0,1]$,
independent of $R$, and $\epsilon(R,k)\in(0,\epsilon(R)/2]$ with the
following property. For $\lambda\in(0,\bar\lambda_k]$ and
$|\epsilon|\le\epsilon(R,k)$, the functional $I_{\epsilon,\lambda,R}$ has
$k$ critical points $u_1^\lambda,\ldots,u_k^\lambda$ whose levels
$h_j^\lambda:=I_{\epsilon,\lambda,R}(u_j^\lambda)$ satisfy
\[
 1<h_1^\lambda,\qquad h_{j+1}^\lambda-h_j^\lambda>1\ \ (1\le j\le k-1),\qquad h_k^\lambda\le h^* ,
\]
where $h^*=h^*(k)$ does not depend on $\epsilon$, $\lambda$ or $R$. We suppress the dependence of $u_j^\lambda$ and $h_j^\lambda$ on $\epsilon$ and $R$.
\end{Lemma}

\begin{proof}
\textbf{Step 1.} Choice of comparison maps and indices. Since
$q_{0,n}\to\infty$ as \(n\to\infty\) by \eqref{eq:q-divergence}, the set
\[
 \mathcal J:=\{n\in\mathbb N^+:\ q_{0,n}<q_{0,n+1}\}
\]
is infinite. For $n\in\mathcal J$ let $g_n:=q_{0,n+1}-q_{0,n}>0$, and
choose $G_n\in\mathcal G_n$ with
\begin{equation}\label{eq:near-minimizer-zero}
 \sup_{u\in Q_n}I_{0,0}(G_n(u))\le q_{0,n}+\frac{g_n}{32}.
\end{equation}
We extend $G_n$ to $D_n\cap \mathcal B_{\rho_{n+1}}$ by $G_n(\omega):=\omega$ for
$\rho_n\le\|\omega\|\le\rho_{n+1}$. The boundary condition on $G_n$ makes
this extension continuous. By Lemma~\ref{lem:orthogonal-decomposition},
every $u\in U_n$ has a unique representation
\[
 u=t\varphi_{n+1}+\omega,\qquad \omega\in D_n,\qquad
 0\le t\le s(\omega):=\bigl(\rho_{n+1}^2-\|\omega\|^2\bigr)^{1/2}.
\]
Define
\begin{equation}\label{eq:fixed-extension}
 \widehat G_n(t\varphi_{n+1}+\omega):=
 \Bigl(1-\frac t{s(\omega)}\Bigr)G_n(\omega)
 +\frac t{s(\omega)}\bigl(t\varphi_{n+1}+\omega\bigr)
 \quad\text{if }s(\omega)>0,
\end{equation}
and set $\widehat G_n(\omega):=\omega$ when $s(\omega)=0$, in which case
$t=0$. The map $\widehat G_n$ is continuous where $s(\omega)>0$.
For $0<s(\omega)<(\rho_{n+1}^2-\rho_n^2)^{1/2}$ we have $\|\omega\|>\rho_n$, hence
$G_n(\omega)=\omega$ and
\[
 \bigl\|\widehat G_n(t\varphi_{n+1}+\omega)-(t\varphi_{n+1}+\omega)\bigr\|_X
 =\Bigl(1-\frac t{s(\omega)}\Bigr)t\|\varphi_{n+1}\|_X
 \le s(\omega)\|\varphi_{n+1}\|_X ,
\]
which tends to zero at the rim. Moreover $\widehat G_n=G_n$ on $Q_n$, where
$t=0$, and $\widehat G_n$ is the identity on the spherical face
$t=s(\omega)$ and on the annulus in $D_n$. Thus $\widehat G_n\in\mathcal K_n$.
Set
\begin{equation}\label{eq:ABn}
 A_n:=\max_{u\in U_n}I_{0,1}\bigl(\widehat G_n(u)\bigr),
 \qquad
 B_n:=\frac1p\max_{u\in Q_n}|G_n(u)|_p^p .
\end{equation}
Both maxima are finite by continuity and compactness of the domains.

Choose $n_1\in\mathcal J$ with $q_{0,n_1+1}>3$. Having fixed $n_j$,
choose $n_{j+1}\in\mathcal J$ with $n_{j+1}>n_j+1$ and
\begin{equation}\label{eq:recursive-index-choice}
 q_{0,n_{j+1}+1}>A_{n_j}+4 .
\end{equation}
This is possible at every step because $q_{0,n}\to\infty$ and $\mathcal J$
is infinite. The indices $n_1<\cdots<n_k$ and the maps
$G_{n_j}$ do not depend on $\lambda$, $\epsilon$ or $R$. Set
\begin{equation}\label{eq:lambda-k-definition}
\bar\lambda_k:=\min\Bigl\{1,\ \min_{1\le j\le k}\frac{g_{n_j}}{32(1+B_{n_j})}\Bigr\}.
\end{equation}

\medskip
\noindent\textbf{Step 2.} Persistence of the gaps in $q_{\lambda,n}$. Fix $\lambda\in(0,\bar\lambda_k]$. Since $\widehat G_{n_j}=G_{n_j}$ on $Q_{n_j}$,
\eqref{eq:near-minimizer-zero} and \eqref{eq:lambda-k-definition} give
\begin{equation}\label{eq:fixed-map-admissible}
 \sup_{u\in Q_{n_j}}I_{0,\lambda}\bigl(\widehat G_{n_j}(u)\bigr)
 \le q_{0,n_j}+\frac{g_{n_j}}{32}+\lambda B_{n_j}
 \le q_{0,n_j}+\frac{g_{n_j}}{16}.
\end{equation}
The admissibility of $G_{n_j}$ gives $q_{\lambda,n_j}\le q_{0,n_j}+g_{n_j}/16$.
Together with \eqref{eq:q-divergence}, this yields
\begin{equation}\label{eq:uniform-local-gap}
 q_{\lambda,n_j+1}-q_{\lambda,n_j}
 \ge q_{0,n_j+1}-q_{0,n_j}-\frac{g_{n_j}}{16}
 =\frac{15}{16}g_{n_j}.
\end{equation}
By \eqref{eq:fixed-map-admissible} and $q_{0,n_j}\le q_{\lambda,n_j}$,
the map $\widehat G_{n_j}$ belongs to the class
\[
 \mathcal K_j^\lambda:=\Bigl\{H\in\mathcal K_{n_j}:\
 I_{0,\lambda}(H(u))\le q_{\lambda,n_j}+\frac{g_{n_j}}8
 \ \text{for all }u\in Q_{n_j}\Bigr\}.
\]

\medskip
\noindent\textbf{Step 3.} Bounds on the perturbed levels. For $j=1,\ldots,k$ set
\begin{equation}\label{eq:selected-perturbed-level}
 h_j^\lambda:=\inf_{H\in\mathcal K_j^\lambda}\ \sup_{u\in U_{n_j}}
 I_{\epsilon,\lambda,R}(H(u)).
\end{equation}
Let $C_R$ be the constant in \eqref{eq2.13}, and let
\begin{equation}\label{eq:tau-epsilon-definition}
 \tau:=\min\Bigl\{\frac12,\ \frac18\min_{1\le j\le k}g_{n_j}\Bigr\},
 \qquad
 \epsilon(R,k):=\min\Bigl\{\frac12\epsilon(R),\ \frac\tau{C_R}\Bigr\}.
\end{equation}
Then $C_R|\epsilon|\le\tau$ for $|\epsilon|\le\epsilon(R,k)$.

Fix $H\in\mathcal K_j^\lambda$ and write $n=n_j$. The half-balls $U_n$
and $-U_n$ cover $Q_{n+1}$ and meet along $\mathcal B_{\rho_{n+1}}\cap D_n$.
On this common face $H$ is odd, by admissibility on $Q_n$ and the
identity condition on the surrounding annulus. The extension
\[
 \widetilde H(u):=
 \begin{cases}
 H(u), & u\in U_n,\\
 -H(-u), & -u\in U_n,
 \end{cases}
\]
is therefore continuous and odd. Its restriction to
$\partial \mathcal B_{\rho_{n+1}}\cap D_{n+1}$ is the identity, so
$\widetilde H\in\mathcal G_{n+1}$. Evenness of $I_{0,\lambda}$ gives
\[
 \sup_{u\in U_n}I_{0,\lambda}(H(u))
 =\sup_{u\in Q_{n+1}}I_{0,\lambda}(\widetilde H(u))\ge q_{\lambda,n+1}.
\]
Taking the infimum and using \eqref{eq2.13} gives
\begin{equation}\label{eq:h-lower-strict}
 h_j^\lambda\ge q_{\lambda,n_j+1}-C_R|\epsilon| .
\end{equation}
For the upper bound, test with $\widehat G_{n_j}\in\mathcal K_j^\lambda$ and
use \eqref{eq2.13} together with $I_{0,\lambda}\le I_{0,1}$. This gives
\begin{equation}\label{eq:h-upper-strict}
 h_j^\lambda\le\sup_{u\in U_{n_j}}I_{\epsilon,\lambda,R}\bigl(\widehat G_{n_j}(u)\bigr)
 \le A_{n_j}+C_R|\epsilon|\le A_{n_j}+\tau .
\end{equation}
By \eqref{eq:uniform-local-gap}, \eqref{eq:h-lower-strict},
$C_R|\epsilon|\le\tau$ and $2\tau\le g_{n_j}/4<\frac{13}{16}g_{n_j}$,
\begin{equation}\label{eq:h-above-base}
 h_j^\lambda\ge q_{\lambda,n_j}+\frac{15}{16}g_{n_j}-\tau
 >q_{\lambda,n_j}+\frac{g_{n_j}}8+\tau
 \ge q_{\lambda,n_j}+\frac{g_{n_j}}8+C_R|\epsilon| .
\end{equation}

\medskip
\noindent\textbf{Step 4.} Criticality of $h_j^\lambda$. Suppose that
$I_{\epsilon,\lambda,R}$ has no critical point at level $h_j^\lambda$. Let
\[
\bar\theta:=\frac12\Bigl(h_j^\lambda-q_{\lambda,n_j}-\frac{g_{n_j}}8-C_R|\epsilon|\Bigr)>0 .
\]
Lemma~\ref{lem2.6} supplies the Palais--Smale condition. Applying
Lemma~\ref{lem2.7} to $I_{\epsilon,\lambda,R}$ at level $h_j^\lambda$ gives a
deformation $\varrho$ and $\theta\in(0,\bar\theta)$. Choose
$H_0\in\mathcal K_j^\lambda$ with
$\sup_{u\in U_{n_j}}I_{\epsilon,\lambda,R}(H_0(u))<h_j^\lambda+\theta$.
Lemma~\ref{lem2.7}(iii) then yields
\begin{equation}\label{eq:deformed-upper}
 \sup_{u\in U_{n_j}}I_{\epsilon,\lambda,R}\bigl(\varrho(1,H_0(u))\bigr)
 \le h_j^\lambda-\theta .
\end{equation}
For $u\in Q_{n_j}$, \eqref{eq2.13} and the definition of
$\mathcal K_j^\lambda$ give
\[
 I_{\epsilon,\lambda,R}(H_0(u))
 \le q_{\lambda,n_j}+\frac{g_{n_j}}8+C_R|\epsilon|=h_j^\lambda-2\bar\theta .
\]
By Lemma~\ref{lem2.7}(ii), $\varrho(1,H_0(u))=H_0(u)$ on $Q_{n_j}$. On
$\mathcal A_{n_j}$ we have $H_0(u)=u$ and, by \eqref{eq:rho-final-choice},
$I_{0,\lambda}(u)\le0$; since $q_{\lambda,n_j}>0$, \eqref{eq:h-above-base}
then gives
\[
 I_{\epsilon,\lambda,R}(H_0(u))\le C_R|\epsilon|<h_j^\lambda-\bar\theta ,
\]
so the deformation fixes these points too. The deformed map is therefore
still in $\mathcal K_j^\lambda$. By
\eqref{eq:selected-perturbed-level} and \eqref{eq:deformed-upper} this
would imply $h_j^\lambda\le h_j^\lambda-\theta$, a contradiction. We conclude that some critical point
$u_j^\lambda$ satisfies $I_{\epsilon,\lambda,R}(u_j^\lambda)=h_j^\lambda$.

\medskip
\noindent\textbf{Step 5.} Separation and uniform upper bound. By
\eqref{eq:h-lower-strict}, \eqref{eq:q-divergence} and $\tau\le1/2$,
\[
 h_1^\lambda\ge q_{0,n_1+1}-\tau>3-\frac12>1 .
\]
For $1\le j\le k-1$, \eqref{eq:recursive-index-choice},
\eqref{eq:h-lower-strict} and \eqref{eq:h-upper-strict} give
\[
 h_{j+1}^\lambda-h_j^\lambda\ge\bigl(q_{0,n_{j+1}+1}-\tau\bigr)-\bigl(A_{n_j}+\tau\bigr)
 >4-2\tau\ge3 .
\]
Finally, with $h^*:=1+\max_{1\le j\le k}\max\{0,A_{n_j}\}$, the estimate
\eqref{eq:h-upper-strict} gives $h_j^\lambda\le h^*$.
\end{proof}

\section{Uniform bounds for critical points}

Fix $k\in\mathbb N^+$ and $R>1$, let $0<\lambda\le\bar\lambda_k$ and
$|\epsilon|\le\epsilon(R,k)$, and let $u$ be one of the critical points
$u_j^\lambda$ given by Lemma~\ref{lem2.9}. With the numbers
\[
 a:=1-2\epsilon\eta_R'(\|u\|^2)P_R(u),\qquad b:=\epsilon\eta_R(\|u\|^2),
\]
which depend on $u$ but not on $x$, \eqref{eq2.3} becomes
\begin{equation}\label{eq3.5}
\begin{aligned}
 &\into\bigl(aDu-b\alpha(x,u,Du)\bigr)\cdot D\phi\dx\\
 &\qquad+\into\bigl(aV(x)u+\lambda|u|^{p-2}u-u\log u^2-b\beta(x,u,Du)\bigr)\phi\dx=0
\end{aligned}
\end{equation}
for every $\phi\in X$.

\begin{Lemma}\label{lem3.1}
There exist constants $M_1,M_2,M_3>0$, depending on $k$ but not on $R$,
$\lambda$, $\epsilon$ or $j$, such that for each $R>1$ one can choose
$\epsilon^*(R,k)\in(0,\epsilon(R,k)]$ for which every $u$ as above with
$|\epsilon|\le\epsilon^*(R,k)$ satisfies
\[
 \|u\|\le M_1,\qquad |u|_\infty\le M_2,\qquad \lambda^{1/p}|u|_p\le M_3 .
\]
\end{Lemma}

\begin{proof}
If $\|u\|^2>R+1$, then $a=1$ and $b=0$. If $\|u\|^2\le R+1$, the
perturbation terms are controlled by Lemmas~\ref{lem2.1}
and~\ref{lem2.2}(a)--(b). In either case there is $C_R\ge1$ such that
\begin{equation}\label{eq:CR-collect}
\begin{aligned}
 &|1-a|\bigl(1+\|u\|^2\bigr)+|bP_R(u)|\\
 &\quad+\Bigl|b\into\bigl(\alpha(x,u,Du)\cdot Du+\beta(x,u,Du)u\bigr)\dx\Bigr|
 \le C_R|\epsilon|,
\end{aligned}
\end{equation}
with the same constant satisfying $|\alpha(x,t,\xi)|\le C_R|\xi|$
and $|\beta(x,t,\xi)|\le C_R|t|$ for all $x,t,\xi$. Set
\[
 \epsilon^*(R,k):=\min\Bigl\{\epsilon(R,k),\ \frac1{4C_R}\Bigr\}.
\]
For $|\epsilon|\le\epsilon^*(R,k)$, these estimates and
$|b|\le|\epsilon|$ yield
\begin{equation}\label{eq3.4}
 \frac12\le a\le\frac32,\qquad |b|C_R\le\frac14,\qquad |bP_R(u)|\le\frac14 .
\end{equation}

Since $I_{\epsilon,\lambda,R}'(u)=0$ and
$I_{\epsilon,\lambda,R}(u)\le h^*$, \eqref{eq:I0}, \eqref{eq:I0prime} and
\eqref{eq2.3} give
\begin{align}
 2h^*&\ge2I_{\epsilon,\lambda,R}(u)-\langle I_{\epsilon,\lambda,R}'(u),u\rangle
 \notag\\
 &=|u|_2^2+\frac{2-p}p\lambda|u|_p^p-2bP_R(u)+(1-a)\|u\|^2
 \notag\\
 &\quad+b\into\bigl(\alpha(x,u,Du)\cdot Du+\beta(x,u,Du)u\bigr)\dx .
 \label{eq3.1}
\end{align}
The sum of the last three terms has absolute value at most
$2C_R|\epsilon|\le\frac12$ by \eqref{eq:CR-collect}. Since $p<2$, it follows that
\begin{equation}\label{eq3.2}
 |u|_2^2+\lambda|u|_p^p\le C .
\end{equation}
The logarithmic Sobolev inequality \eqref{eq:log-sobolev} now gives
$\into u^2\log u^2\dx\le\frac12|Du|_2^2+C$. Inserting this bound and
$|bP_R(u)|\le\frac14$ into the energy inequality
$I_{\epsilon,\lambda,R}(u)\le h^*$ yields
$\frac14\|u\|^2+\frac\lambda p|u|_p^p\le C$. In particular,
\begin{equation}\label{eq3.3}
 \|u\|^2+\lambda|u|_p^p\le C .
\end{equation}

For $M>0$ and $s\ge0$, set
$u_M:=\min\{|u|,M\}$ and test \eqref{eq3.5} with $\phi=uu_M^{2s}$.
This function belongs to $X$ because $t\mapsto t\min\{|t|,M\}^{2s}$ is
Lipschitz and vanishes at the origin. Its gradient satisfies
\[
 D(uu_M^{2s})=\bigl(1+2s\mathbf 1_{\{|u|<M\}}\bigr)u_M^{2s}Du
 \quad\text{a.e.},
\]
so \eqref{eq3.4} yields
\[
\begin{aligned}
 \into\bigl(aDu-b\alpha(x,u,Du)\bigr)\cdot D(uu_M^{2s})\dx
 &\ge(a-|b|C_R)\into\bigl(1+2s\mathbf 1_{\{|u|<M\}}\bigr)u_M^{2s}|Du|^2\dx\\
 &\ge\frac14\into\bigl(1+2s\mathbf 1_{\{|u|<M\}}\bigr)u_M^{2s}|Du|^2\dx .
\end{aligned}
\]
On the other hand, the chain rule gives
\[
 |D(uu_M^s)|^2\le(s+1)\bigl(1+2s\mathbf 1_{\{|u|<M\}}\bigr)u_M^{2s}|Du|^2 .
\]
The terms involving $V$ and $\lambda$ in \eqref{eq3.5} are nonnegative
for this test function. Combining the two gradient estimates with
$|b\beta(x,u,Du)|\le|u|/4$ and
$(t^2\log t^2)_+\le2C_\sigma|t|^{2+\sigma}$ gives
\begin{equation}\label{eq3.6}
 |D(uu_M^s)|_2^2\le C(s+1)^2\into\bigl(u^2+|u|^{2+\sigma}\bigr)u_M^{2s}\dx .
\end{equation}
Choose
\[
 \max\Bigl\{\frac N2,\frac2\sigma\Bigr\}<q<\frac{2^*}\sigma ,
\]
which is possible because $\sigma<2^*-2=4/(N-2)$. Since $2<\sigma q<2^*$,
\eqref{eq3.3} yields
$\bigl||u|^\sigma\bigr|_q=|u|_{\sigma q}^\sigma\le C$.
Write $w:=uu_M^s$ and $\nu:=N/(2q)\in(0,1)$. Interpolation at
$2q/(q-1)\in(2,2^*)$ gives
$|w|_{2q/(q-1)}\le|w|_2^{1-\nu}|w|_{2^*}^\nu$. It follows from
H\"older's inequality that
\[
 \into|u|^\sigma w^2\dx\le\bigl||u|^\sigma\bigr|_q|w|_{2q/(q-1)}^2
 \le C|w|_2^{2(1-\nu)}|w|_{2^*}^{2\nu}.
\]
By Sobolev's inequality, \eqref{eq3.6} and Young's inequality,
\[
 |w|_{2^*}^2\le C(s+1)^2\bigl(|w|_2^2+|w|_2^{2(1-\nu)}|w|_{2^*}^{2\nu}\bigr)
 \le\frac12|w|_{2^*}^2+C(s+1)^{2/(1-\nu)}|w|_2^2 .
\]
Absorbing the first term on the right and letting $M\to\infty$, we obtain
by monotone convergence, whenever $u\in L^{2(s+1)}$,
\[
 |u|_{2^*(s+1)}\le\bigl(C(s+1)^{2/(1-\nu)}\bigr)^{\frac1{2(s+1)}}
 |u|_{2(s+1)} .
\]
Starting from $u\in L^2$, iterate with $s_m+1=(2^*/2)^m$, $m\ge0$.
The product of the iteration factors converges because
$\sum_m m(2/2^*)^m<\infty$. This gives $|u|_\infty\le C|u|_2\le M_2$.
\end{proof}

\begin{Lemma}\label{lem11}
There is $M_4>0$, depending only on $N,p,V,M_1,M_2$, such that
every $u$ in Lemma~\ref{lem3.1} satisfies $|Du|_\infty\le M_4$.
In particular, $M_4$ does not depend on $R$, $\lambda$, $\epsilon$ or $j$.
\end{Lemma}

\begin{proof}
Write $u(x)=U(r)$, where $r=|x|$. Since $u\in H^1_r(\RN)$,
$U\in H^1_{\rm loc}(0,\infty)$ and
\[
 Du(x)=U'(r)\frac{x}{r}\quad\text{for a.e.\ }x\in\RN.
\]
By ${\bf(F)}$ and the definition of the cutoffs, $F_R(x,t,\xi)$
depends on $x$ and $\xi$ only through $|x|$ and $|\xi|$.
Thus $\alpha=\partial_\xi F_R$ is parallel to $\xi$ for $\xi\ne0$
and vanishes at $\xi=0$. Since $V$ is radial, we may write
\[
\begin{aligned}
 aDu-b\alpha(x,u,Du)&=\Phi(r)\frac{x}{r},\\
 aV(x)u+\lambda|u|^{p-2}u-u\log u^2-b\beta(x,u,Du)&=\Psi(r).
\end{aligned}
\]

By Lemma~\ref{lem2.2}(a)--(b) and \eqref{eq3.4},
\[
 |b\alpha(x,u,Du)|\le\frac14|Du|,
 \qquad |b\beta(x,u,Du)|\le\frac14|u|.
\]
It follows that
\[
 \Bigl(a-\frac14\Bigr)|U'(r)|\le|\Phi(r)|
 \le\Bigl(a+\frac14\Bigr)|U'(r)|.
\]
Let
\[
 \Lambda_0:=1+M_2^{p-1}+\frac32|V|_\infty M_2
 +\max_{|t|\le M_2}|t\log t^2|+\frac14M_2.
\]
Since $\frac12\le a\le\frac32$, $0<\lambda\le1$ and
$|u|_\infty\le M_2$ by Lemma~\ref{lem3.1}, we have
\begin{equation}\label{eq:radial-flux-structure}
 \frac14|U'(r)|\le|\Phi(r)|\le2|U'(r)|,\qquad
 |\Psi(r)|\le\Lambda_0\quad\text{for a.e.\ }r>0.
\end{equation}

Taking $\phi(x)=\zeta(|x|)$, $\zeta\in C_c^\infty(0,\infty)$,
in \eqref{eq3.5} and using polar coordinates, we obtain
\[
 \int_0^\infty\Phi(r)\zeta'(r)r^{N-1}\,\mathrm dr
 =-\int_0^\infty\Psi(r)\zeta(r)r^{N-1}\,\mathrm dr.
\]
Thus
\begin{equation}\label{eq:radial-flux-ode}
 \bigl(r^{N-1}\Phi(r)\bigr)'=r^{N-1}\Psi(r)
 \quad\text{in }\mathcal D'(0,\infty).
\end{equation}
Since $r^{N-1}\Psi(r)$ is locally integrable on $(0,\infty)$,
$r^{N-1}\Phi(r)$ has a locally absolutely continuous representative.
The same holds for $\Phi$ on $(0,\infty)$. We use these
representatives below.

Let $\omega_{N-1}:=|\mathbb S^{N-1}|$. By
\eqref{eq:radial-flux-structure} and Lemma~\ref{lem3.1},
\[
 \int_0^\infty|\Phi(t)|^2t^{N-1}\,\mathrm dt
 \le4\int_0^\infty|U'(t)|^2t^{N-1}\,\mathrm dt
 =\frac4{\omega_{N-1}}\into|Du|^2\dx
 \le\frac{4M_1^2}{\omega_{N-1}}.
\]
Since $|\Psi|\le\Lambda_0$, the right-hand side of
\eqref{eq:radial-flux-ode} is integrable near the origin.
Thus $c_*:=\lim_{r\to0^+}r^{N-1}\Phi(r)$ exists and
\[
 r^{N-1}\Phi(r)=c_*+\int_0^r t^{N-1}\Psi(t)\,\mathrm dt,
 \qquad r>0.
\]
If $c_*\ne0$, then $|r^{N-1}\Phi(r)|\ge|c_*|/2$ for all
$r\in(0,\delta)$ with $\delta>0$ sufficiently small.
Since $N\ge3$, this gives
\[
 \int_0^\delta|\Phi(r)|^2r^{N-1}\,\mathrm dr
 \ge\frac{|c_*|^2}{4}\int_0^\delta r^{1-N}\,\mathrm dr
 =+\infty,
\]
a contradiction. Hence $c_*=0$ and
\begin{equation}\label{eq:radial-flux-origin}
 |\Phi(r)|\le\frac{\Lambda_0}{r^{N-1}}
 \int_0^r t^{N-1}\,\mathrm dt
 =\frac{\Lambda_0}{N}r,\qquad r>0.
\end{equation}
In particular, $|\Phi(r)|\le\Lambda_0/N$ for $0<r\le1$.

Now fix $r\ge1$. Since $\Phi$ is continuous on $[r,r+1]$,
there is $s\in[r,r+1]$ such that
\[
 |\Phi(s)|=\min_{r\le t\le r+1}|\Phi(t)|.
\]
As $[r,r+1]$ has length one, we have
\[
\begin{aligned}
 |\Phi(s)|^2
 &\le\int_r^{r+1}|\Phi(t)|^2\,\mathrm dt\\
 &\le\frac1{r^{N-1}}\int_r^{r+1}|\Phi(t)|^2t^{N-1}\,\mathrm dt
 \le\frac{4M_1^2}{\omega_{N-1}r^{N-1}}.
\end{aligned}
\]
Integrating \eqref{eq:radial-flux-ode} from $r$ to $s$, we have
\[
 r^{N-1}\Phi(r)=s^{N-1}\Phi(s)
 -\int_r^s t^{N-1}\Psi(t)\,\mathrm dt.
\]
Since $s\le r+1\le2r$ and $s-r\le1$, we obtain
\begin{equation}\label{eq:radial-flux-exterior}
\begin{aligned}
 |\Phi(r)|
 &\le\Bigl(\frac sr\Bigr)^{N-1}|\Phi(s)|
 +\frac{\Lambda_0}{r^{N-1}}\int_r^s t^{N-1}\,\mathrm dt\\
 &\le\Bigl(\frac sr\Bigr)^{N-1}
 \bigl(|\Phi(s)|+\Lambda_0(s-r)\bigr)\\
 &\le2^{N-1}\Bigl(\frac{2M_1}{\sqrt{\omega_{N-1}}}
 +\Lambda_0\Bigr).
\end{aligned}
\end{equation}
Finally, \eqref{eq:radial-flux-structure} gives
$|U'(r)|\le4|\Phi(r)|$ for a.e.\ $r>0$. Combining
\eqref{eq:radial-flux-origin} and \eqref{eq:radial-flux-exterior},
we obtain $|Du|_\infty\le M_4$, where
\[
 M_4:=4\max\Bigl\{\frac{\Lambda_0}{N},\
 2^{N-1}\Bigl(\frac{2M_1}{\sqrt{\omega_{N-1}}}
 +\Lambda_0\Bigr)\Bigr\}.
\]
\end{proof}

Because $M_1$, $M_2$ and $M_4$ do not depend on $R$, we may now fix the
truncation radius
\[
 R_1>\max\{M_1^2,M_2,M_4^2\}+2
\]
and restrict $\epsilon$ to $|\epsilon|\le\epsilon^*(R_1,k)$. For every
$0<\lambda\le\bar\lambda_k$ and
$j\in\{1,\ldots,k\}$, the critical point $u=u_j^\lambda$ of $I_{\epsilon,\lambda,R_1}$
from Lemma~\ref{lem2.9} satisfies, by Lemmas~\ref{lem3.1} and~\ref{lem11},
\[
 |u|\le M_2<R_1,\qquad |Du|^2\le M_4^2<R_1\ \text{a.e.},\qquad
 \|u\|^2\le M_1^2<R_1 .
\]
The arguments of all three cutoffs therefore lie in the interval where
$\eta_{R_1}=1$ and $\eta_{R_1}'=0$. It follows that
\[
\begin{gathered}
 F_{R_1}(x,u,Du)=F(x,u,Du),\qquad a=1,\qquad b=\epsilon,\\
 \alpha(x,u,Du)=F_\xi(x,u,Du),\qquad
 \beta(x,u,Du)=F_t(x,u,Du).
\end{gathered}
\]
Substitution into \eqref{eq3.5} yields
\begin{equation}\label{eq:untruncated-regularized-identity}
\begin{aligned}
 &\into\bigl(Du\cdot D\phi+V(x)u\phi\bigr)\dx
 +\lambda\into|u|^{p-2}u\phi\dx-\into u\log u^2\,\phi\dx\\
 &\qquad-\epsilon\into\bigl(F_\xi(x,u,Du)\cdot D\phi+F_t(x,u,Du)\phi\bigr)\dx=0
\end{aligned}
\end{equation}
for every $\phi\in X$. By ${\bf(F)}$ and the bounds on $u$ and $Du$,
\[
 |F(x,u,Du)|\le C|u|^2,\qquad |F_\xi(x,u,Du)|\le C|Du|,\qquad
 |F_t(x,u,Du)|\le C|u| .
\]
These estimates and $u\in X$ ensure that every term in
\eqref{eq:untruncated-regularized-identity} and \eqref{eq:reg-energy} is
finite, and the cutoff identities give $I_{\epsilon,\lambda,R_1}(u)=I_{\epsilon,\lambda}(u)$.

To extend \eqref{eq:untruncated-regularized-identity} to arbitrary
$\phi\in C_0^\infty(\RN)$, we use the averaging argument for symmetric
criticality \cite{Palais1979}. Denote the left-hand side of
\eqref{eq:untruncated-regularized-identity} by $\ell(\phi)$. The bounds
above make $\ell$ continuous on $H_0^1(B)$ for every ball $B$ centered at
the origin. Differentiating the identity $F(gx,t,g\xi)=F(x,t,\xi)$ in
assumption ${\bf(F)}$ gives $F_\xi(gx,t,g\xi)=gF_\xi(x,t,\xi)$ and
$F_t(gx,t,g\xi)=F_t(x,t,\xi)$ for $g\in O(N)$. Since $u$ and $V$ are
radial, the change of variables $y=gx$ yields
$\ell(\phi\circ g)=\ell(\phi)$. Averaging $\phi$ with respect to the
normalized Haar measure $\mathrm dg$ on $O(N)$ gives
$\bar\phi:=\int_{O(N)}\phi\circ g\,\mathrm dg\in C_{0,r}^\infty(\RN)\subset X$.
Consequently,
\[
 \ell(\phi)=\int_{O(N)}\ell(\phi\circ g)\,\mathrm dg=\ell(\bar\phi)=0 .
\]

In what follows, $I_{\epsilon,\lambda}'(u)=0$ means that $u$ satisfies
\eqref{eq:untruncated-regularized-identity}. Since the two energies
coincide at the points $u_j^\lambda$, Lemma~\ref{lem2.9} gives
\[
 I_{\epsilon,\lambda}(u_{j+1}^\lambda)-I_{\epsilon,\lambda}(u_j^\lambda)=h_{j+1}^\lambda-h_j^\lambda>1,
 \qquad j=1,\ldots,k-1 .
\]
For every $j=1,\ldots,k$, $0<\lambda\le\bar\lambda_k$ and
$|\epsilon|\le\epsilon^*(R_1,k)$, the uniform bounds take the form
\begin{equation}\label{eq:uniform-bounds}
 \|u_j^\lambda\|+\lambda^{1/p}|u_j^\lambda|_p+|u_j^\lambda|_\infty+|Du_j^\lambda|_\infty\le K,
 \qquad K:=M_1+M_2+M_3+M_4 .
\end{equation}

\section{Passage to the limit and proof of Theorem~\ref{thm1.1}}

Fix $k\in\mathbb N^+$, and let $R_1$ and $K$ be as in Section~3. By
${\bf(F)}$ there is $C_K\ge1$ such that, for $x\in\RN$, $|t|\le K$ and
$|\xi|\le K$,
\begin{equation}\label{eq4.3}
 |F_t(x,t,\xi)|\le C_K|t|,\qquad |F_\xi(x,t,\xi)|\le C_K|\xi|,\qquad
 |F_{t\xi}(x,t,\xi)|+\|F_{\xi\xi}(x,t,\xi)\|\le C_K .
\end{equation}
Here $F_{t\xi}:=\partial_tF_\xi$, and $\|F_{\xi\xi}\|$ is the operator
norm of the Hessian of $F$ in $\xi$. Choose
\begin{equation}\label{eq4.4}
 \epsilon_k\in\bigl(0,\epsilon^*(R_1,k)\bigr]
 \quad\text{with}\quad
 \epsilon_kC_K\le\frac18\min\{1,V_0\}.
\end{equation}
The next lemma passes to the limit $\lambda\to0^+$; compare
\cite[Theorem~1.1]{MR2988727}.

\begin{Lemma}\label{lem4.1}
Fix $|\epsilon|\le\epsilon_k$ and $j\in\{1,\ldots,k\}$. For a sequence
$\lambda_n\in(0,\bar\lambda_k]$ tending to zero, let $u_n:=u_j^{\lambda_n}$ be
the critical point at level $h_j^{\lambda_n}$ given by Lemma~\ref{lem2.9} with $R=R_1$ and $\lambda=\lambda_n$.
By Section~3, in particular \eqref{eq:uniform-bounds}, these points satisfy
\begin{equation}\label{eq4.1}
 I_{\epsilon,\lambda_n}'(u_n)=0,\qquad
 1<I_{\epsilon,\lambda_n}(u_n)\le h^*,\qquad
 \|u_n\|+\lambda_n^{1/p}|u_n|_p+|u_n|_\infty+|Du_n|_\infty\le K .
\end{equation}
Up to a subsequence, $u_n\to u$ strongly in $H^1_r(\RN)$, where $u\ne0$ is a
finite-energy critical point of $I_\epsilon$. Along this subsequence,
\[
 \lambda_n|u_n|_p^p\to0,\qquad
 I_\epsilon(u)=\lim_{n\to\infty}I_{\epsilon,\lambda_n}(u_n).
\]
\end{Lemma}

\begin{proof}
The bounds in \eqref{eq4.1} and the compact radial embedding yield, after
passage to a subsequence, a function $u\in H^1_r(\RN)$ such that
\begin{equation}\label{eq4.2}
\begin{gathered}
 u_n\rightharpoonup u\ \text{in }H^1_r(\RN),\qquad
 Du_n\stackrel{*}{\rightharpoonup}Du\ \text{in }L^\infty(\RN;\RN),\\
 u_n\to u\ \text{in }L^s(\RN)\ (2<s<2^*),\qquad
 u_n\to u\ \text{a.e.\ in }\RN .
\end{gathered}
\end{equation}
In particular, $|u|\le K$ and $|Du|\le K$ a.e.

\medskip
\noindent\textbf{Step 1.} Local strong convergence of the gradients.
Write
\[
 \mathbf a(x,t,\xi):=\xi-\epsilon F_\xi(x,t,\xi),\qquad
 f_n:=u_n\log u_n^2-\lambda_n|u_n|^{p-2}u_n-V(x)u_n+\epsilon F_t(x,u_n,Du_n).
\]
The identity \eqref{eq:untruncated-regularized-identity} becomes
$\into \mathbf a(x,u_n,Du_n)\cdot D\phi\dx=\into f_n\phi\dx$ for $\phi\in X$.
The choice of $\epsilon_k$ in \eqref{eq4.4} and the bounds on $F_\xi$ and $F_{\xi\xi}$
in \eqref{eq4.3} imply that, whenever $|t|,|\xi|,|\xi'|\le K$,
\begin{equation}\label{eq5.4}
\begin{gathered}
 |\mathbf a(x,t,\xi)|\le2|\xi|,\\
 \bigl(\mathbf a(x,t,\xi)-\mathbf a(x,t,\xi')\bigr)\cdot(\xi-\xi')
 \ge(1-|\epsilon|C_K)|\xi-\xi'|^2\ge\frac12|\xi-\xi'|^2 .
\end{gathered}
\end{equation}
Since $|u_n|\le K$ and $|Du_n|\le K$, we also have
\begin{equation}\label{eq5.6}
 \sup_n|f_n|_\infty\le C .
\end{equation}
Fix $T>0$ and a radial $\zeta\in C_0^\infty(\RN)$ with $0\le \zeta\le1$ and $\zeta=1$
on $B_T$. Testing with $\zeta(u_n-u)\in X$ yields
\begin{equation}\label{eq5.7}
\begin{aligned}
 \into \zeta\,\mathbf a(x,u_n,Du_n)\cdot D(u_n-u)\dx
 &=\into f_n\zeta(u_n-u)\dx\\
 &\quad-\into(u_n-u)\mathbf a(x,u_n,Du_n)\cdot D\zeta\dx=o(1),
\end{aligned}
\end{equation}
where the last equality follows from \eqref{eq5.4}, \eqref{eq5.6}, the
uniform $H^1$ bound and the local $L^2$ convergence of $u_n$.
The bound on $F_{t\xi}$ in \eqref{eq4.3} gives
\[
 |\mathbf a(x,u_n,Du)-\mathbf a(x,u,Du)|\le C_K|u_n-u| .
\]
Thus $\mathbf a(x,u_n,Du)\to \mathbf a(x,u,Du)$ in $L^2(\operatorname{supp}\zeta)$.
Pairing this convergence with $D(u_n-u)\rightharpoonup0$ in $L^2$ gives
\begin{equation}\label{eq5.8}
 \into \zeta\,\mathbf a(x,u_n,Du)\cdot D(u_n-u)\dx=o(1).
\end{equation}
Subtracting \eqref{eq5.8} from \eqref{eq5.7} and using the monotonicity
estimate in \eqref{eq5.4}, we obtain
\[
 \frac12\int_{B_T}|D(u_n-u)|^2\dx
 \le\into \zeta\bigl(\mathbf a(x,u_n,Du_n)-\mathbf a(x,u_n,Du)\bigr)\cdot D(u_n-u)\dx=o(1).
\]
This proves $Du_n\to Du$ in $L^2_{\rm loc}$. A diagonal subsequence
satisfies $Du_n\to Du$ a.e.

\medskip
\noindent\textbf{Step 2.} Passage to the limit in the weak formulation.
The averaging argument in Section~3 extends
\eqref{eq:untruncated-regularized-identity} to every test function
$\phi\in C_0^\infty(\RN)$. The bound
$|u_n|\le K$ gives
\[
 \lambda_n\Bigl|\into|u_n|^{p-2}u_n\phi\dx\Bigr|
 \le\lambda_nK^{p-1}|\phi|_1\to0 .
\]
The linear terms converge by \eqref{eq4.2}. For the remaining terms,
Step~1 and continuity give almost everywhere convergence of
$u_n\log u_n^2$, $F_\xi(x,u_n,Du_n)$ and $F_t(x,u_n,Du_n)$. These
functions are uniformly bounded on the support of $\phi$ by
\eqref{eq4.1} and \eqref{eq4.3}, so dominated convergence gives
\eqref{eq:weak}.

\medskip
\noindent\textbf{Step 3.} Uniform decay and finite energy.
The bounds on $u_n$ in \eqref{eq4.1}, the bounds $|u|\le K$ and $|Du|\le K$ stated
after \eqref{eq4.2}, and \eqref{eq4.3} give
\[
 |F_\xi(x,v,Dv)|\le C_K|Dv|,\qquad |F_t(x,v,Dv)|\le C_K|v|
 \qquad\text{for }v=u_n\text{ and }v=u .
\]

To control the tails we use an elementary inequality for the continuous
radial profile of $v(x)=W(|x|)\in H^1_r(\RN)$: for every $r>0$,
\begin{equation}\label{eq:exterior-radial-bound}
 |W(r)|^2\le\frac{r^{1-N}}{\omega_{N-1}}
 \int_{|x|>r}\bigl(|Dv|^2+v^2\bigr)\dx .
\end{equation}
Indeed, $|(W^2)'|\le W^2+|W'|^2\in L^1(r,\infty)$, so
$W^2$ has a finite limit at infinity. This limit is zero because
$\int_r^\infty W^2\,\mathrm ds<\infty$. Integrating $(W^2)'$ then gives
\[
 W(r)^2\le\int_r^\infty\bigl(W^2+|W'|^2\bigr)\mathrm ds
 \le r^{1-N}\int_r^\infty\bigl(W^2+|W'|^2\bigr)s^{N-1}\,\mathrm ds,
\]
which proves \eqref{eq:exterior-radial-bound}. Applying
\eqref{eq:exterior-radial-bound} to $u_n$ and
using \eqref{eq4.1}, we get $|u_n(x)|\le C|x|^{-(N-1)/2}$ for $|x|\ge1$
and all $n$. We may therefore fix $T_0>1$ such that, for every $n$,
\begin{equation}\label{eq4.5}
 |u_n(x)|\le1,\qquad |u(x)|\le1,\qquad |x|\ge T_0 .
\end{equation}
The bound for $u$ holds for a.e.\ $x$, by the a.e.\ convergence in
\eqref{eq4.2}.
For $T\ge T_0$ choose a radial $\chi_T\in C^\infty(\RN,[0,1])$ with
\[
 \chi_T=0\ \text{in }B_T,\qquad
 \chi_T=1\ \text{in }\RN\setminus B_{T+1},\qquad
 |D\chi_T|\le2 .
\]
Testing \eqref{eq:untruncated-regularized-identity} with
$\chi_T^2u_n\in X$ yields
\begin{equation}\label{eq4.6}
\begin{aligned}
 &\into\chi_T^2\bigl(|Du_n|^2+V(x)u_n^2\bigr)\dx
 +\lambda_n\into\chi_T^2|u_n|^p\dx\\
 &\quad=\into\chi_T^2u_n^2\log u_n^2\dx
 -2\into\chi_Tu_nDu_n\cdot D\chi_T\dx\\
 &\qquad+\epsilon\into F_\xi(x,u_n,Du_n)\cdot
 \bigl(\chi_T^2Du_n+2\chi_Tu_nD\chi_T\bigr)\dx\\
 &\qquad+\epsilon\into F_t(x,u_n,Du_n)\chi_T^2u_n\dx .
\end{aligned}
\end{equation}
On the support of $\chi_T$ the logarithmic term is nonpositive by
\eqref{eq4.5}. Using \eqref{eq4.3} and \eqref{eq4.4} for the perturbation,
we bound the right-hand side of \eqref{eq4.6} by
\[
 \frac18\into\chi_T^2|Du_n|^2\dx+\frac{V_0}8\into\chi_T^2u_n^2\dx
 +3\into\chi_T|u_n||Du_n||D\chi_T|\dx .
\]
By Young's inequality and $|D\chi_T|\le2$,
$3\chi_T|u_n||Du_n||D\chi_T|\le\frac14\chi_T^2|Du_n|^2
+36u_n^2\mathbf 1_{\{T<|x|<T+1\}}$. Dropping the nonnegative $\lambda_n$-term
and using $V\ge V_0$, we arrive at
\begin{equation}\label{eq4.7}
 c_0\into\chi_T^2\bigl(|Du_n|^2+u_n^2\bigr)\dx
 \le C_0\int_{T<|x|<T+1}u_n^2\dx,
\end{equation}
where $c_0:=\min\{5/8,\,7V_0/8\}$ and $C_0:=36$. Set
\[
 E_n(T):=\int_{|x|>T}\bigl(|Du_n|^2+u_n^2\bigr)\dx .
\]
Since $\chi_T=1$ outside $B_{T+1}$, \eqref{eq4.7} implies
$c_0E_n(T+1)\le C_0\bigl(E_n(T)-E_n(T+1)\bigr)$, or equivalently
\[
 E_n(T+1)\le\frac{C_0}{c_0+C_0}E_n(T).
\]
Iterating this inequality and using $\sup_nE_n(T_0)<\infty$, we obtain
constants $C,c>0$, independent of $n$, such that
\begin{equation}\label{eq4.8}
 E_n(T)\le Ce^{-cT},\qquad T\ge T_0 .
\end{equation}
By weak lower semicontinuity on $\{|x|>T\}$,
\begin{equation}\label{eq4.9}
 E(T):=\int_{|x|>T}\bigl(|Du|^2+u^2\bigr)\dx\le\liminf_{n\to\infty}E_n(T)
 \le Ce^{-cT}.
\end{equation}
Applying \eqref{eq:exterior-radial-bound} to both energy tails in
\eqref{eq4.8} and \eqref{eq4.9}, and decreasing $c$ if necessary, we find
that for all $n$
\begin{equation}\label{eq4.10}
 |u_n(x)|+|u(x)|\le Ce^{-c|x|},\qquad |x|\ge T_0 .
\end{equation}
This decay gives the required logarithmic integrability,
\begin{equation}\label{eq4.11}
 u\log u^2\in L^2(\RN),\qquad u^2\log u^2\in L^1(\RN).
\end{equation}
Indeed, by \eqref{eq:log-elementary}, for $|t|\le1$,
\[
 |t\log t^2|^2\le4C_\sigma^2|t|^{2-2\sigma},\qquad
 |t^2\log t^2|\le2C_\sigma|t|^{2-\sigma}.
\]
In view of \eqref{eq4.5} and \eqref{eq4.10}, the right-hand sides with
$t=u(x)$ have integrable exponential bounds outside $B_{T_0}$. On $B_{T_0}$
both logarithmic expressions are bounded. The same decay estimate and
\eqref{eq4.1} also give a bound without the factor $\lambda_n$,
\begin{equation}\label{eq:uniform-unweighted-Lp}
 \sup_n|u_n|_p^p+|u|_p^p<\infty .
\end{equation}

The initial estimates of this step show that $F_\xi(x,u,Du)\in L^2$
and $F_t(x,u,Du)\in L^2$. Integrating the bound for $F_t$ in \eqref{eq4.3}
from $0$ to $u$ and using $F(x,0,\xi)=0$, we obtain
\[
 |F(x,u,Du)|\le\int_0^{|u|}C_Ks\,\mathrm ds=\frac{C_K}2|u|^2 .
\]
In particular, $F(x,u,Du)\in L^1$. Together with \eqref{eq4.11} and the
weak formulation from Step~2, this proves $I_\epsilon'(u)=0$ in the sense
of Definition~\ref{def:solution}.

\medskip
\noindent\textbf{Step 4.} Global strong convergence and convergence of the nonlinear energies. For each fixed $T>0$, Step~1 and \eqref{eq4.2} imply
$u_n\to u$ in $H^1(B_T)$. Splitting the norm at radius $T$ gives
\[
 \|u_n-u\|_{H^1(\RN)}^2\le C\|u_n-u\|_{H^1(B_T)}^2+CE_n(T)+CE(T).
\]
Taking $n\to\infty$ and then $T\to\infty$, we deduce from \eqref{eq4.8}
and \eqref{eq4.9} that
\begin{equation}\label{eq4.13}
 u_n\to u\quad\text{in }H^1_r(\RN).
\end{equation}
Since $|u_n|,|u|\le K$ and
$t\mapsto t^2\log t^2$ is Lipschitz on $[-K,K]$, we have
$\int_{B_T}|u_n^2\log u_n^2-u^2\log u^2|\dx\to0$ for every $T$. Outside
$B_{T_0}$, $|t^2\log t^2|\le2C_\sigma|t|^{2-\sigma}\ (|t|\le1)$, \eqref{eq4.5} and \eqref{eq4.10}
give $|u_n^2\log u_n^2|+|u^2\log u^2|\le Ce^{-c|x|}$, with $C,c$
independent of $n$. Combining the local convergence with this tail bound yields
\begin{equation}\label{eq4.14}
 \into u_n^2\log u_n^2\dx\to\into u^2\log u^2\dx .
\end{equation}
For the perturbation, \eqref{eq4.3} and $F(x,0,\xi)=0$ give
$|F(x,t,\xi)|\le C_Kt^2$ for $|t|,|\xi|\le K$. The integrands
$F(x,u_n,Du_n)$ converge a.e.\ by Step~1 and continuity. Their majorants
$C_Ku_n^2$ converge in $L^1$ to $C_Ku^2$ by \eqref{eq4.13}, so the
generalized dominated convergence theorem yields
\begin{equation}\label{eq4.16}
 \into F(x,u_n,Du_n)\dx\to\into F(x,u,Du)\dx .
\end{equation}

\medskip
\noindent\textbf{Step 5.} Energy of the limit.
The uniform $L^p$ bound in \eqref{eq:uniform-unweighted-Lp} implies
\begin{equation}\label{eq:regularization-vanishes}
 0\le\lambda_n|u_n|_p^p\le C\lambda_n\to0 .
\end{equation}
By \eqref{eq4.13}, \eqref{eq4.14}, \eqref{eq4.16} and
\eqref{eq:regularization-vanishes},
\begin{equation}\label{eq4.22}
 I_\epsilon(u)=\lim_{n\to\infty}I_{\epsilon,\lambda_n}(u_n).
\end{equation}
The lower bound in \eqref{eq4.1} now gives $I_\epsilon(u)\ge1>0=I_\epsilon(0)$,
which proves $u\ne0$.
\end{proof}

\begin{proof}[\textbf{Proof of Theorem~\ref{thm1.1}}]
Fix $k\in\mathbb N^+$ and $|\epsilon|\le\epsilon_k$. Since
$\epsilon_k\le\epsilon^*(R_1,k)\le\epsilon(R_1,k)$,
Lemmas~\ref{lem2.9}, \ref{lem3.1}, \ref{lem11} and \ref{lem4.1} apply with $R=R_1$. Let $\lambda_n:=\bar\lambda_k/(n+1)$. For $j=1,\ldots,k$ let
$u_{n,j}:=u_j^{\lambda_n}$ be the critical point at level $h_j^{\lambda_n}$
given by Lemma~\ref{lem2.9} with
$\lambda=\lambda_n$ and $R=R_1$, and let
$h_{n,j}:=I_{\epsilon,\lambda_n}(u_{n,j})$. By Lemma~\ref{lem2.9} and
Section~3,
\begin{equation}\label{eq:regularized-energy-separation}
 h_{n,j+1}-h_{n,j}>1,\qquad j=1,\ldots,k-1,\ n\ge1 .
\end{equation}
Apply Lemma~\ref{lem4.1} successively for $j=1,\ldots,k$, each time
extracting a subsequence of the preceding one. Along the resulting common
subsequence there are $u_1,\ldots,u_k\in H^1_r(\RN)$ such that, for every $j$,
\[
 u_{n,j}\to u_j\ \text{in }H^1_r(\RN),\qquad
 I_\epsilon'(u_j)=0,\qquad u_j\ne0,\qquad
 I_\epsilon(u_j)=\lim_{n\to\infty}h_{n,j}.
\]
By \eqref{eq:regularized-energy-separation},
\[
 I_\epsilon(u_{j+1})-I_\epsilon(u_j)
 =\lim_{n\to\infty}\bigl(h_{n,j+1}-h_{n,j}\bigr)\ge1,
 \qquad j=1,\ldots,k-1 .
\]
In particular $I_\epsilon(u_1)<\cdots<I_\epsilon(u_k)$, so $u_1,\ldots,u_k$
are $k$ distinct nontrivial radial weak solutions of \eqref{eq1.1}.
Their energies are finite, and $I_\epsilon(u_1)=\lim_{n\to\infty}h_{n,1}\ge1$
because $h_{n,1}>1$ by Lemma~\ref{lem2.9}.
\end{proof}

\linespread{1.05}\selectfont
\medskip
\noindent{\bf CRediT authorship contribution statement.}
Chen Huang, Xian Zhang and Jiazheng Zhou: Conceptualization, Formal
analysis, Investigation, Writing -- original draft, Writing -- review \&
editing.

\medskip
\noindent{\bf Data availability.}
No datasets were generated or analyzed in this study.

\medskip
\noindent{\bf Acknowledgements.}
C. Huang was supported by the National Natural Science Foundation of China
under Grant No.~12601203. J. Zhou was supported by CNPq/Brazil (Grant No. 304627/2023-2).

\end{document}